\documentclass[11pt,letterpaper]{article}

\usepackage[margin=0.95in]{geometry}
\usepackage[T1]{fontenc}
\usepackage{lmodern}
\usepackage{microtype}
\usepackage{mathtools,amssymb,bm}
\usepackage{graphicx,xcolor}
\usepackage[font=small,labelfont=bf,figurename=Fig.]{caption}
\usepackage{booktabs}
\usepackage{algorithm}
\usepackage[noend]{algpseudocode}
\usepackage{placeins}
\usepackage{authblk}
\usepackage[numbers,sort&compress]{natbib}
\usepackage[hidelinks]{hyperref}
\usepackage{bookmark}

\makeatletter
\let\standardseccntformat\@seccntformat
\renewcommand{\@seccntformat}[1]{\csname the#1\endcsname.\quad}
\makeatother

\renewenvironment{abstract}{%
  \small
  \begin{center}\bfseries\abstractname\end{center}
  \noindent
}{\par}
\newtheorem{proposition}{Proposition}
\date{}

\def\R{\mathbb{R}}
\def\C{\mathbb{C}}

\def\Koop{\mathcal{K}}

\title{Identifying non-autonomous dynamics via hierarchical Koopman representations: Dynamical reorganization during sleep-state transitions}

\author[a]{Geonhee Ryu}
\author[b]{Hyunmin Lee}
\author[c,d]{Hiromasa Funato}
\author[c,e,f]{Masashi Yanagisawa}
\author[b]{Staci J. Kim}
\author[g,1,2]{Hyukpyo Hong}
\author[b,h,i,1]{Dae Wook Kim}

\affil[a]{Department of Mathematics, Pohang University of Science and Technology, Pohang, Republic of Korea}
\affil[b]{Department of Brain \& Cognitive Sciences, KAIST, Daejeon, Republic of Korea}
\affil[c]{International Institute for Integrative Sleep Medicine (WPI-IIIS), University of Tsukuba, Tsukuba, Ibaraki, Japan}
\affil[d]{Department of Anatomy, Graduate School of Medicine, Toho University, Tokyo, Japan}
\affil[e]{Department of Molecular Genetics, University of Texas Southwestern Medical Center, Dallas, TX, USA}
\affil[f]{Life Science Center for Survival Dynamics, Tsukuba Advanced Research Alliance, University of Tsukuba, Tsukuba, Japan}
\affil[g]{Department of Mathematics, University of Wisconsin--Madison, Madison, WI, USA}
\affil[h]{KAIST Institute for Human Augmentation Convergence, KAIST, Daejeon, Republic of Korea}
\affil[i]{KAIST-Formosa Bio R\&D Center, KAIST, Daejeon, Republic of Korea}

\begin{document}
\maketitle

{\small\raggedright\noindent
\textsuperscript{1}To whom correspondence should be addressed. E-mail: hhong78@kias.re.kr (H.H.), daewook@kaist.ac.kr (D.W.K.).\\[5pt]
\textsuperscript{2}Present address: Center for AI and Natural Sciences, Korea Institute for Advanced Study, Seoul 02455, Republic of Korea\par}

\begin{abstract}
Biophysical systems often evolve under unknown time-varying influences. Learning such non-autonomous dynamics from limited and sparsely sampled observations is particularly challenging, as it requires not only reconstructing nonlinear state dynamics but also resolving how the dynamics themselves change over time. To address this challenge, we combine Koopman theory, which represents nonlinear dynamics as linear evolution in a function space, with hierarchical representation learning. The proposed method, Koopman Identification of Non-autonomous Dynamics (KIND), linearizes and then autonomizes the dynamics across state, Koopman, and latent spaces. This hierarchy yields interpretable low-dimensional representations of non-autonomous dynamics and reconstructs continuous trajectories from a single initial condition. This continuous reconstruction works even over time horizons beyond the training window, as KIND learns the underlying governing dynamics rather than merely interpolating between discrete measurements. We demonstrate the effectiveness of KIND on nonlinear and chaotic systems, including a non-autonomous Lorenz attractor, where it consistently achieves lower reconstruction errors than baseline methods. Finally, we apply KIND to mouse electroencephalography recordings across sleep-state transitions. KIND reveals pronounced non-autonomy during non-rapid eye movement (NREM)-to-REM transitions, which may serve as a macroscopic marker of the progressive shift in cortical activity toward occipital regions. This pattern is consistent across two independent cohorts, supporting its robustness to batch-related variability. Together, our work highlights the potential of combining the flexibility of deep learning with the physical interpretability of Koopman embeddings to characterize non-autonomous dynamics.
\end{abstract}
\smallskip
{\small\noindent\textbf{Keywords.} Non-autonomous dynamics $|$ Koopman operator $|$ Representation learning $|$ Sleep dynamics\par}

\newpage

\section{Introduction}
Advances in deep learning have facilitated the identification of nonlinear dynamical systems from observed data, even when their governing equations are unknown. Such data-driven approaches have transformed research across the biological sciences, including neuroscience~\cite{raut2025arousal} and structural biology~\cite{jumper2021highly}, where dynamical models often remain elusive. This transformation has been driven largely by advances in representation learning~\cite{gilpin2024generative, brunton2024promising, vinuesa2026explainable}. For example, low-dimensional latent representations that enable linear embeddings of nonlinear dynamics have been successfully identified using autoencoders~\cite{lusch2018deep}. Combining this autoencoder approach with the symbolic regression method, sparse identification of nonlinear dynamics (SINDy)~\cite{brunton2016SINDy}, further enables the joint discovery of latent coordinates and parsimonious dynamical models~\cite{champion2019data}. 

One key factor behind these successes is that representation learning is grounded in a rigorous theoretical foundation: nonlinear dynamics in a state space can be represented as linear evolution in a lifted function space~\cite{koopman1931hamiltonian, koopman1932dynamical}.
This principle, rooted in Koopman operator theory, has facilitated a shift from first-principles derivations and asymptotic reductions toward data-driven formulations of dynamical models within operator-theoretic frameworks~\cite{Brunton2022SIAMReviews, korda2018linear, williams2015data, kaiser2021data, mezic2015applications, proctor2018generalizing}. Notably, this paradigm shift has accelerated over the past decade as a central open challenge of obtaining finite-dimensional coordinate systems and Koopman embeddings in which nonlinear dynamics appear approximately linear has been actively addressed through the advent of big data and advances in deep neural networks~\cite{han2020deep, hey2009fourth, wehmeyer2018time, mardt2018vampnets, takeishi2017learning, yeung2019learning, otto2019linearly, li2017extended, gao2026sparse}. This progress has been further fueled by the development and extension of numerical algorithms, such as the dynamic mode decomposition (DMD)~\cite{schmid2010dynamic, schmid2011application, proctor2016dynamic, kutz2016multiresolution, Schmid2022DMDreview, sekizawa2026koopman}, the eigensystem realization algorithm (ERA)~\cite{juang1993identification, juang1985eigensystem}, and the Ho--Kalman algorithm~\cite{ho1966effective}, that bridge Koopman theory and practical applications~\cite{mezic2005spectral, rowley2009spectral, tu2013dynamic, kutz2016dynamic, korda2018convergence, colbrook2024multiverse}.

Despite the wave of data-driven approaches combined with Koopman operator theory, numerous systems remain challenging to analyze~\cite{kejriwal2024challenges}. This challenge mainly arises because existing methods generally assume that the underlying dynamics do not depend explicitly on time (i.e., are autonomous)~\cite{lusch2018deep, champion2019data, colbrook2024multiverse, yeung2019learning, han2020deep}, whereas in real-world systems, particularly biophysical systems, the dynamics themselves often evolve over time under external forcings, time-varying inputs, or changing environmental conditions~\cite{zhao2003dynamical, kloeden2011nonautonomous, kloeden2013nonautonomous}. For example, sleep dynamics are modulated by circadian, homeostatic, neuromodulatory, and metabolic processes~\cite{borbely1982two, phillips2007quantitative, borbely2016two, pace2002neurobiology, sulaman2023neuro}. At the systems level, cortical activity undergoes structured reorganization during sleep-state transitions, including a progressive shift toward occipital regions during non-rapid eye movement (NREM)-to-REM transitions~\cite{wang2022rem}.

The importance of developing data-driven methods for non-autonomous systems has recently gained recognition~\cite{majji2010TVERA, proctor2016dynamic, kutz2016multiresolution, mezic2016KMD, proctor2018generalizing, giannakis2019spatiotemporal, gueho2021time, qin2021data, lin2023learning, lu2024data, hao2024deepTV, zhai2025bridging, panahi2026prl}. Specifically, DMD has been extended to account for non-autonomy by incorporating external inputs or control, as in DMD with control~\cite{proctor2016dynamic}, or by resolving dynamics across multiple time scales, as in multi-resolution DMD~\cite{kutz2016multiresolution}. More recent methods locally parameterize time-varying inputs and learn the resulting local dynamics using neural networks~\cite{qin2021data} or reduced-order surrogate models~\cite{lu2024data}. Another deep learning method tracks nonlinear time-varying dynamics by iteratively updating Koopman representations using successive batches of state--control data, under the assumption that the dynamics are locally time-invariant~\cite{hao2024deepTV}. Under a similar assumption, time-varying SINDy (TVSINDy) identifies evolving governing equations by iteratively applying SINDy over short time windows~\cite{li2019discovering}. Another approach is to directly parameterize time-dependent vector fields with neural networks, as in neural ordinary differential equations (ODEs)~\cite{Chen2018NeuralODE}.

However, existing approaches face limitations when the sources of non-autonomy are unknown and observations are limited or sparsely sampled. Methods based on external inputs or control require such inputs to be observed or specified~\cite{proctor2016dynamic, qin2021data}, whereas local or window-based approaches rely on sufficiently dense observations to resolve temporal variations in the dynamics~\cite{macesic2018koopman}. Directly parameterizing time-dependent dynamics with neural networks can relax some of these requirements, but does not explicitly characterize how the underlying dynamical structure evolves over time~\cite{fronk2023interpretable}.

Here, we introduce Koopman Identification of Non-autonomous Dynamics (KIND), a data-driven framework for learning non-autonomous nonlinear dynamics from limited and sparsely sampled observations without prior knowledge of time-varying inputs or governing equations. KIND is structured as a hierarchical autoencoder with two successive levels of representation learning. The first encoder builds on time-varying ERA (TVERA), which identifies nonlinear, time-varying dynamics through a sequence of linear, time-varying realizations~\cite{majji2010TVERA,gueho2021time}, to learn linear, time-varying Koopman representations of the observed dynamics. The second encoder maps the resulting time-varying Koopman matrices into linear, autonomous latent dynamics. This hierarchical representation enables continuous estimation of the time-varying Koopman dynamics and reconstruction of continuous trajectories from a single initial condition. We demonstrated the performance and interpretability of KIND across nonlinear and chaotic systems, including a non-autonomous Lorenz attractor. We further showed that KIND outperformed existing methods, including neural ODE, in learning non-autonomous dynamics across varying amounts of training data. Finally, we moved beyond numerical experiments and applied KIND to mouse electroencephalography (EEG) recordings. KIND revealed elevated non-autonomy during NREM-to-REM transitions at both the Koopman and latent levels, corresponding to the progressive shift in cortical activity toward occipital regions. Notably, these patterns are consistent across two independent cohorts collected approximately five years apart, supporting robustness to batch-related variability. These findings suggest that KIND can uncover evolving dynamical rules directly from EEG features in a fully data-driven manner.

\section{Problem Formulation and Proposed Framework}
In this section, we describe the class of non-autonomous dynamical systems considered in this work, introduce the Koopman operator framework as a theoretical basis for lifting these dynamics into a linear representation, and present KIND as a method for learning such representations from data.

\subsection*{Non-autonomous dynamical systems and Koopman operators}
\begin{figure}[tbp]
\centering
\includegraphics[width=\linewidth, height=0.58\textheight, keepaspectratio, page=1]{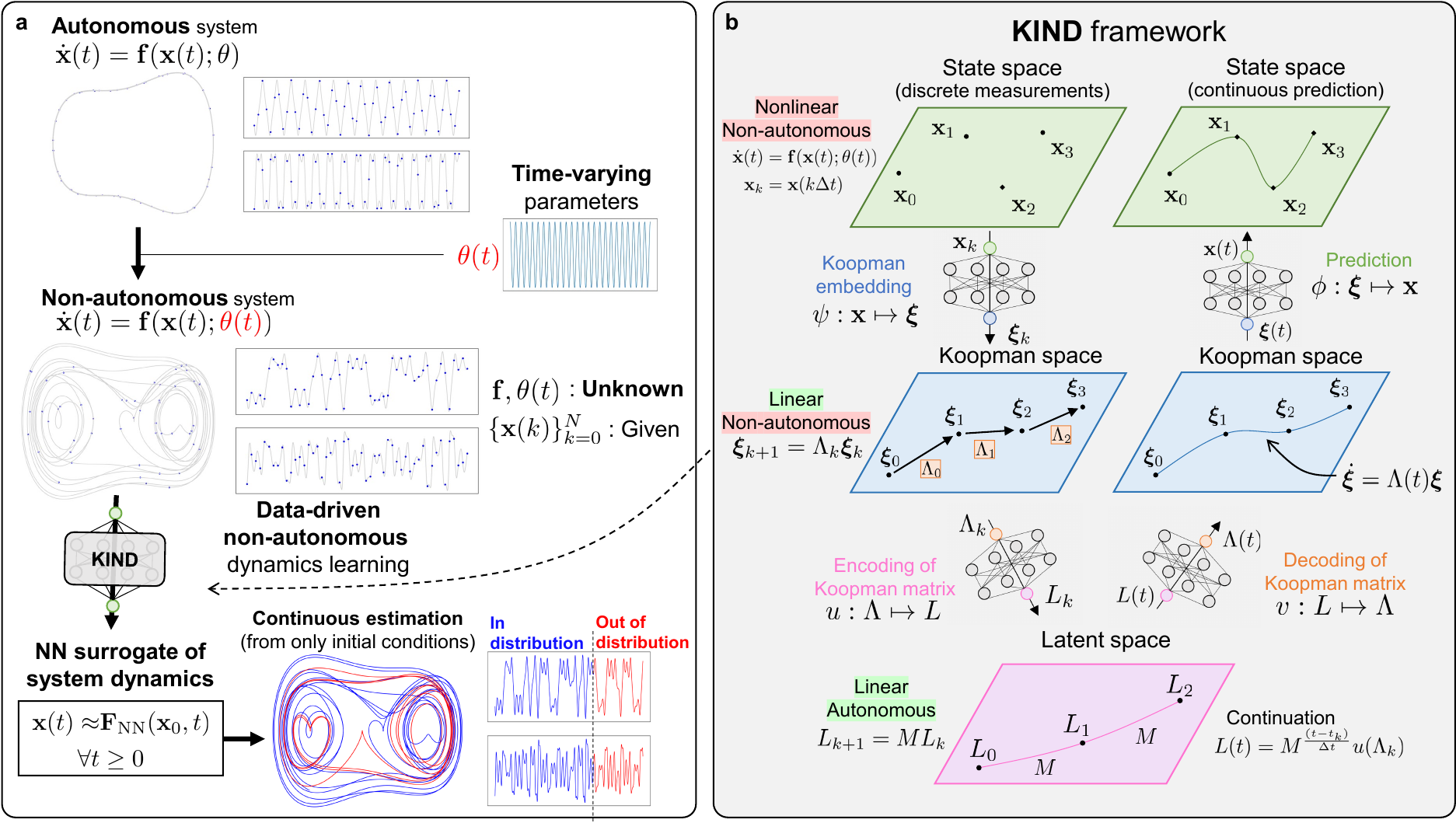}
\caption{\textbf{Data-driven non-autonomous dynamics learning via Koopman operator and neural networks.} 
\textbf{(a)} Non-autonomous systems with time-varying parameters $\theta(t)$ exhibit more complex dynamics. Learning such dynamics is challenging when $\theta(t)$ is unknown and only discrete state observations $\mathbf{x}(k)$ are available. To address this, Koopman Identification of Non-autonomous Dynamics (KIND), a data-driven framework that combines time-varying Koopman operator theory with neural networks, is proposed. This provides a neural network (NN) surrogate model that discovers the underlying dynamics thereby enabling continuous trajectory estimation from only a single initial condition over both in-distribution and out-of-distribution time windows.
\textbf{(b)} Schematic of the KIND architecture. KIND operates across three spaces: the state, Koopman, and latent spaces. 
The states $\mathbf{x}$ in the state space, showing \emph{nonlinear non-autonomous} dynamics, are embedded as functionals $\bm \xi$ into the Koopman space by $\psi:\mathbf{x}\mapsto\bm{\xi}$.
The functionals $\bm \xi$'s are governed by the \emph{linear, non-autonomous} dynamics $\bm\xi_{k+1} =  \Lambda_k \bm\xi_k$ with time-varying Koopman matrices $\Lambda_k$. These Koopman matrices are mapped to latent matrices $L$ by the encoder $u:\Lambda\mapsto L$ and governed by \emph{linear, autonomous} dynamics, $L_{k+1} = ML_k$. This enables the continuation of the dynamics in the latent space as $L(t)=M^{(t-t_k)/\Delta t}u(\Lambda_k)$ for $t\in[t_k,t_{k+1}]$. Finally, starting from the continuous dynamics in the latent space, the decoder $v$ and the inverse Koopman embedding $\phi$ invert this process back into the state space, yielding continuous estimations of $\mathbf{x}(t)$.
}\label{fig:schematic}
\end{figure}

Autonomous dynamical systems, often formulated as $\dot{\mathbf x}(t)=\mathbf{f}(\mathbf x(t))$, are widely used to model physical and biological processes. However, many real-world systems are also influenced by external factors or their own developmental processes, causing the vector field $\mathbf{f}$ to evolve over time (Fig.~\ref{fig:schematic}a). Such effects can be represented by introducing time-varying parameters into the governing equation, leading to the more general class of \emph{non-autonomous} dynamical systems \cite{clemson2014discerning, ashwin2017parameter}. A non-autonomous dynamical system can be described by the following system of ODEs with time-varying parameters $\theta(t)$: 
\begin{equation} \label{eq:nonautonomous-dynamics}
\begin{aligned}
\dot{\mathbf x}(t)& =\mathbf{f}(\mathbf x(t);\theta(t))\\
&= \mathbf{f}_t(\mathbf x(t)),
\end{aligned}
\end{equation}
where $\mathbf{f}_t$ denotes the same system with the time-varying parameters encoded as its subscript $t$.  
Unlike autonomous systems, the evolution of non-autonomous systems depends not only on the current state $\mathbf{x}$ but also on time, as the governing parameters vary continuously. This time-dependence gives rise to substantially more complex behavior than that of autonomous counterparts, making non-autonomous systems considerably more challenging to analyze and learn from data.

In order to tackle this problem, we employ the Koopman operator theory, which offers an operator-theoretic viewpoint of dynamical systems~\cite{koopman1931hamiltonian, koopman1932dynamical}. 
This shifts the perspective from the state $\mathbf{x} \in \mathbb{R}^n$ to \emph{Koopman coordinates}\footnote{Such scalar-valued functions in the Koopman space are usually referred to as \emph{observables} in the literature, but we use the term, \emph{Koopman coordinates}, for the sake of clarity in this work.}, i.e., scalar-valued functions $\xi:\R^n \to \C$ defined on the state space. The \emph{Koopman operator} $\Koop^{(\textrm{cont})}_t$ associated with the non-autonomous system (\eqref{eq:nonautonomous-dynamics}) acts as $\Koop^{(\textrm{cont})}_t \, \xi = \xi \circ \mathbf{F}_t,$
transforming the nonlinear state-space dynamics into a \emph{linear} evolution in a function space. The price paid for linearity is infinite-dimensionality, but finite-dimensional projections of the Koopman operator still capture physically meaningful dynamical features~\cite{mezic2016KMD, macesic2018koopman, Zhang2019OnlineDMD, Mezic2013AnnRevFluid, Schmid2022DMDreview, Brunton2022SIAMReviews, colbrook2024multiverse}.

In practice, the state is observed only at discrete times, so it is convenient to work with the discrete-time counterpart of \eqref{eq:nonautonomous-dynamics}. Denoting by $\mathbf{F}_k:\R^n\to\R^n$ the flow map from time $t_k$ to $t_{k+1}$, the dynamics read $\mathbf x_{k+1}=\mathbf{F}_k(\mathbf x_k)$, and the associated Koopman operator acts as $\Koop_k\,\xi=\xi\circ \mathbf{F}_k$, so that $\xi(\mathbf x_{k+1})=\Koop_k\,\xi(\mathbf x_k)$. The time-dependence of the vector field is thus inherited by the operator, which now forms a sequence $\{\Koop_k\}$ rather than a single fixed operator as in the autonomous case~\cite{gueho2021time}.

Since $\Koop_k$ is infinite-dimensional, it cannot be used directly in computation, and finite-dimensional approximations are required. Restricting the operator to a finite set of Koopman coordinates yields a linear time-varying system~\cite{shokoohi1987identification, majji2010TVERA, gueho2021time},
\begin{equation}\label{eq:LTV}
\begin{aligned}
\bm\xi_{k+1}&=\Lambda_k\bm\xi_k,\\
\hat{\mathbf x}_k&=C_k\bm\xi_k,
\end{aligned}
\end{equation}
where $\Lambda_k\in\C^{m\times m}$ is a sequence of evolution matrices, $C_k\in\C^{n\times m}$ is a linear decoder acting at the measurement times, and $\hat{\mathbf x}_k$ denotes the resulting reconstruction of $\mathbf x_k$.
Such a realization can be obtained from state measurements by TVERA~\cite{majji2010TVERA, gueho2021time}, which recovers the evolution matrices together with their eigendecompositions, so that $\Lambda_k$ can be taken diagonal and its entries identified with the time-varying Koopman eigenvalues (see Materials and Methods for details). In this representation, the nonlinearity of the state-space dynamics is encoded into the Koopman coordinates, and the non-autonomy is carried entirely by the time-dependence of $\Lambda_k$. 

The linear time-varying representation, however, yields only a sequence of matrices sampled at the measurement times, without a rule describing how $\Lambda_k$ itself evolves. Thus, estimates are restricted to the observed time points and cannot be extended between or beyond them~\cite{gueho2021time}. KIND addresses this limitation by introducing a latent space in which the Koopman matrices themselves evolve linearly and autonomously, thereby recovering their continuous-time evolution, as described below.

\subsection*{Koopman identification of non-autonomous dynamics (KIND)}
We now describe how KIND operates, following the schematic in Fig.~\ref{fig:schematic}b. KIND proceeds across three spaces: the state, Koopman, and latent spaces. Moving from the state space to the Koopman space removes the nonlinearity, and moving further to the latent space removes the remaining time-dependence, so that the dynamics become progressively simpler at each level. The mappings between the spaces are parameterized by fully connected neural networks and learned from data.

KIND first identifies the Koopman matrices $\Lambda_k$ in \eqref{eq:LTV} from the measured trajectories using TVERA~\cite{majji2010TVERA}, which allows $\Lambda_k$ to be taken diagonal (see SI Appendix, Section~\ref{sec:TVEREA1} for details). At this stage, however, the Koopman matrices are available only at the measurement times, with no rule describing how they evolve between them.

To obtain such a rule, KIND learns a second representation of $\Lambda_k$ itself. An encoder $u$ maps each Koopman matrix to a latent variable $L_k=u(\Lambda_k)\in\C^{l}$, and a decoder $v$ maps it back, while a trainable diagonal matrix $M$ advances the latent variable by one step, $L_{k+1}=ML_k$. 
The three components (i.e., $u$, $v$, and $M$) are trained jointly to satisfy three conditions: $v$ inverts $u$, $v(Mu(\Lambda_k))$ matches $\Lambda_{k+1}$, and the latent evolution remains consistent with the encoded trajectory (see Materials and Methods for detailed loss functions). The resulting latent dynamics governed by the single matrix $M$ are both linear and autonomous, in contrast to the linear but non-autonomous dynamics in the Koopman space and the nonlinear non-autonomous dynamics in the state space.

Since the matrix $M$ governs the evolution at every step, its fractional powers make the latent variable evolve continuously. Specifically, within each measurement interval, fractional powers of $M$ extend the latent evolution to intermediate times, $L(t)=M^{(t-t_k)/\Delta t}u(\Lambda_k)$ for $t\in[t_k,t_{k+1}]$, where $\Delta t$ is the measurement interval.
Decoding the continuously indexed latent variable through $v$ yields Koopman matrices at arbitrary times (i.e., $\Lambda(t)$), which govern
\begin{equation}\label{eq:xi-continuous}
\dot{\bm\xi}(t)=\Lambda(t)\bm\xi(t),\qquad \bm\xi(0)=\bm\xi_0 .
\end{equation}

It remains to connect \eqref{eq:xi-continuous} to the state space. Since the decoder matrices $C_k$ in \eqref{eq:LTV} are defined only at the measurement times, KIND learns two fully connected neural networks that play this role continuously. An initial Koopman embedding $\psi:\mathbf x_0\mapsto\bm\xi_0$ maps the initial state into the Koopman space, and an inverse Koopman embedding $\phi$ maps the Koopman coordinates back to the state space. Since the same Koopman coordinate can, in principle, recur at different times under non-autonomous dynamics, $\phi$ additionally takes the time $t$ as input, $\phi:(\bm\xi(t),t)\mapsto\mathbf x(t)$, to resolve this ambiguity. Both networks are trained to minimize the discrepancy between $\phi(\bm\xi(t_k),t_k)$ and the measured states $\mathbf x_k$ (see Materials and Methods for details).

Once trained, KIND estimates a trajectory from an initial state alone. The initial embedding $\psi$ maps $\mathbf x_0$ to $\bm\xi_0$, \eqref{eq:xi-continuous} is then integrated to obtain $\bm\xi(t)$, and the inverse embedding $\phi$ maps it back to $\mathbf x(t)$ at any time of interest. The estimate is defined at arbitrary times rather than only at the measurement times, and requires no access to the governing equations.

\section{Results}

\begin{figure}[tbp]
\centering
\includegraphics[width=\linewidth, height=0.58\textheight, keepaspectratio, page=2]{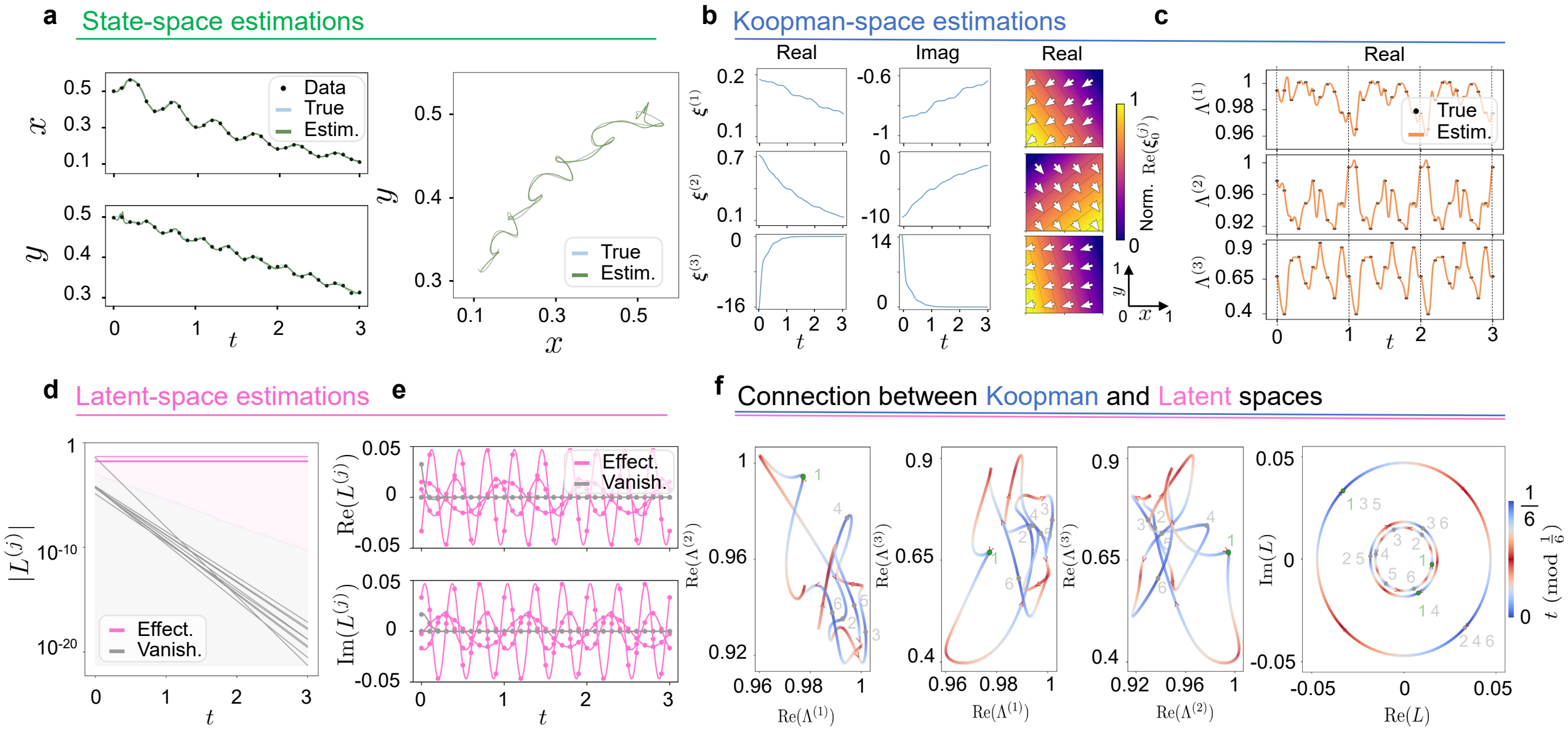}
\caption{\textbf{Estimation results on an illustrative example in \eqref{eq:illustrative-model}.}
\textbf{(a)} KIND, trained with discrete measurements at a sampling interval of $\Delta t=0.1$, accurately estimates the continuous evolution of the state variables $\mathbf{x}(t) = (x(t),y(t))$ over $t \in [0,3]$ using only the initial state $(x_0,y_0) = (0.5,0.5)$.
\textbf{(b)} The initial state used in (a) is mapped to the initial Koopman coordinate $\bm\xi_0$, which evolves according to $\bm\xi'=\Lambda(t)\bm\xi$ to generate the continuous trajectory of $\bm\xi(t)$.
The real and imaginary parts of all three entries of $\bm \xi(t)$ decay toward zero (left and middle columns), consistent with the convergence of $\mathbf{x}(t)$ to the origin in (a). 
To identify distinct roles of the Koopman coordinates in capturing the dynamics in the state space, the real parts of $\bm \xi_0$ are visualized as heatmaps over the state space, with the gradient shown as white arrows (right column).
The first entry captures the global convergence toward the origin, the second captures the zigzag transient pattern, and the third accounts for the residual dynamics not explained by the first two.
\textbf{(c)} Estimated eigenvalue trajectories $\Lambda^{(1)}, \Lambda^{(2)}, \Lambda^{(3)}$ of the Koopman evolution matrices over time (real parts shown). All three components exhibit persistent oscillatory behavior throughout $t \in [0, 3]$ with the period of $1.0$. 
\textbf{(d, e)} The Koopman matrices are embedded in the latent space as the latent variable $L\in\mathbb C^{12}$ over time. The moduli of all 12 entries of $L$ clearly separate the three effective components (pink; d) from nine vanishing components (gray; d). This separation reveals that the latent representation is intrinsically low-dimensional, with its dynamics concentrated in the three effective components. The effective components follow simple, regular periodic patterns in contrast to the complex periodic patterns of $\Lambda^{(j)}$ in (c), indicating that the encoder $u$ successfully maps the high-complexity Koopman eigenvalue dynamics into a compact, structured latent space (e).
\textbf{(f)} Geometric correspondence between the Koopman evolution matrices $\Lambda^{(j)}$ and the latent matrix $L$ via the encoder $u$ and decoder $v$. The three pairwise trajectory plots (left) show that the eigenvalue components $\Lambda^{(1)}, \Lambda^{(2)}, \Lambda^{(3)}$ trace intricate, highly entangled curves in the Koopman space, colored by $t \pmod{1/6}$ to highlight the underlying periodicity. In contrast, the effective components of $L$ lie on a simple closed curve near the unit circle in the complex plane (right), with labeled points indicating corresponding time indices across panels. The encoder $u$ thus learns a deformation map that untangles the complex geometry of the Koopman eigenvalue trajectories into a regular, low-dimensional periodic orbit in the latent space.
}
\label{fig:illustrative-model}
\end{figure}

\begin{figure}[tbp]
\centering
\includegraphics[width=\linewidth, height=0.58\textheight, keepaspectratio, page=3]{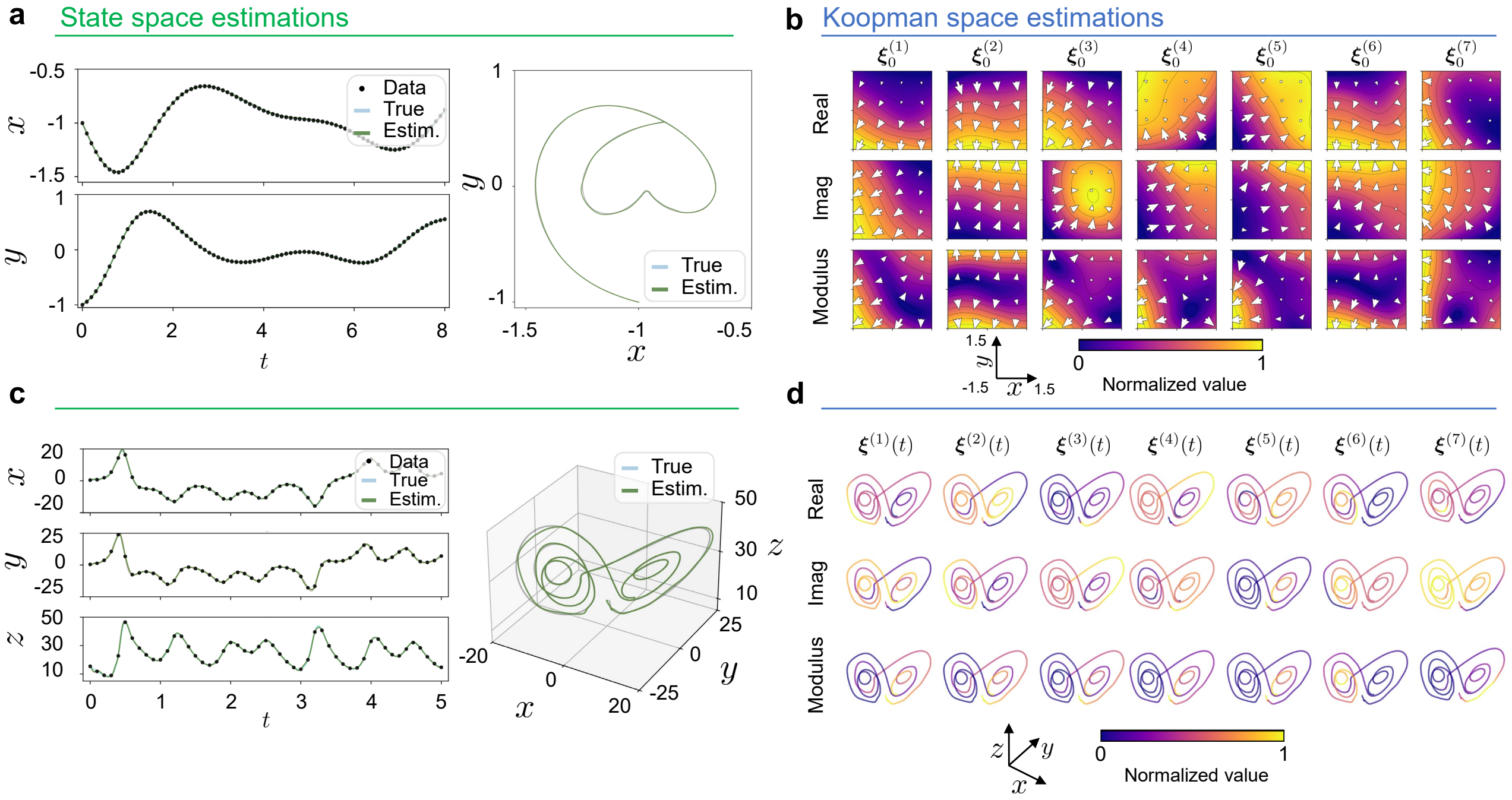}
\caption{\textbf{Estimation results on chaotic systems.}
\textbf{(a)} State-space estimation for the chaotic Duffing oscillator in \eqref{eq:Duffing-oscillator}. KIND accurately recovers the full trajectory of the state variables from the single initial condition $(x_0,y_0 )=(-1,-1)$ alone.
\textbf{(b)} Koopman coordinates $\xi_0^{(j)}$ are visualized as heatmaps over the state space, with the gradient shown as white arrows. The gradient captures key geometric features of dynamics encoded by the Koopman coordinates, such as the variation along the $y$-axis (e.g., Re($\bm\xi^{(2)}_0$) and Im($\bm\xi^{(2)}_0$)) or the distance from the origin (e.g., Im($\bm\xi^{(3)}_0$)).
\textbf{(c)} For the non-autonomous Lorenz attractor in \eqref{eq:Lorenz}, KIND accurately recovers the evolution of the state variable $\mathbf{x}(t)$.
\textbf{(d)} Corresponding Koopman coordinates $\bm{\xi}^{(j)}(t)$ are visualized along $\mathbf{x}(t)$ according to their values at each time $t$. Note that the Koopman coordinates are colored along $\mathbf{x}(t)$, rather than over the state space as in (b), since points away from $\mathbf{x}(t)$ correspond to transient trajectories that are dynamically distinct from the asymptotic behavior on the Lorenz attractor itself.
Key geometric features of the attractor are reflected in individual Koopman coordinates: for example, the imaginary part of $\bm{\xi}^{(3)}(t)$ and the real part of $\bm{\xi}^{(4)}(t)$ capture the separation between the two lobes, while $\bm{\xi}^{(6)}(t)$ encodes the radial structure within the left lobe.
}
\label{fig:chaotic-example}
\end{figure}

We demonstrate the KIND framework on three nonlinear, non-autonomous dynamical systems: an illustrative example, the Duffing oscillator with a periodic driving force, and a non-autonomous variant of the Lorenz attractor. For each system, we estimate state trajectories and further investigate what dynamical features the learned Koopman coordinates capture.

\subsection*{KIND accurately estimates states and reveals Koopman dynamics of a non-autonomous system}
We first examine how KIND learns non-autonomous dynamics, providing accurate state estimates and meaningful Koopman representations. As an illustrative example, we consider the following nonlinear system with time-varying parameters from~\cite{gueho2021time}:
\begin{equation}\label{eq:illustrative-model}
    \begin{aligned}
        \dot x&=\mu(t)x, \\
    \dot y&=\lambda(t)(y-x^2) ,
    \end{aligned}
\end{equation}
where $\mu(t)=-0.5+1.5\sin(4\pi t)$ and $\lambda(t)=-0.2+0.5\cos(6\pi t)$. These time-varying parameters have negative time-averaged values, causing trajectories to approach the origin (Fig. \ref{fig:illustrative-model}a). 

KIND was trained with 36 simulated trajectories over $t \in [0,3]$ with a measurement interval of $\Delta t=0.1$, using initial conditions sampled uniformly from $[0,1]^2$. After training, KIND accurately estimated a trajectory with the initial condition $\mathbf{x}_0=(0.5,0.5)$ (Fig.~\ref{fig:illustrative-model}a). Notably, since KIND learns the governing dynamics rather than fitting observations directly, it produces continuous estimates over $t \in [0,3]$, not only at the discrete measurement times.

Beyond the state-space analysis, we analyzed three Koopman coordinates, $\bm\xi=(\xi^{(1)},\xi^{(2)},\xi^{(3)})$, obtained by mapping the estimated trajectory in the state space into the Koopman space. The Koopman coordinates evolve according to $\bm\xi'=\Lambda(t)\bm\xi$, and their real and imaginary parts approach zero (left and middle, Fig.~\ref{fig:illustrative-model}b). This captures that the estimated trajectory approaches the origin.

To further examine the relationship between the learned Koopman dynamics and the state-space dynamics, we visualized the real parts of the Koopman coordinates as heat maps over the state space $[0,1]^2$ (right, Fig.~\ref{fig:illustrative-model}b), as in \cite{colbrook2024beyond, colbrook2024rigorous, mezic2016KMD, raut2025arousal}. The real part of the first coordinate, $\xi^{(1)}_0$, showed gradients toward the origin, depicted as white arrows. This indicates that $\xi^{(1)}_0$ mainly captures the decaying behavior of the dynamical system. The second coordinate, $\xi^{(2)}_0$, shows variations toward the right-bottom corner in its real part, meaning that $\xi^{(2)}_0$ captures the other direction of the zigzag pattern of the trajectory (i.e., from the left-top corner to the right-bottom corner). Lastly, the real part of $\xi^{(3)}_0$ showed a direction that is slightly different from that of $\xi^{(1)}_0$, indicating that it explains residual complexity such as the swirling pattern of the trajectory. The patterns observed at the initial time were also present for $t>0$, further confirming the persistence of the relationship between each Koopman coordinate and the corresponding state-space trajectory dynamics (Fig.~\ref{fig:Koopman-encoder-map}).

We next examined the time-varying Koopman matrix $\Lambda(t) = \operatorname{diag}(\Lambda^{(1)}(t), \Lambda^{(2)}(t), \Lambda^{(3)}(t)) \in \mathbb{C}^{3\times 3}$, which governs the evolution of the learned Koopman coordinates. The real parts, $\operatorname{Re}(\Lambda^{(i)}(t))$, of the three diagonal entries are shown in Fig.~\ref{fig:illustrative-model}c. These exhibit oscillatory behavior with a period of $1$. This indicates that KIND successfully learned the non-autonomous nature of the system (\eqref{eq:illustrative-model}): the period of $1$ is the least common period of the time-varying parameters $\mu(t)$ and  $\lambda(t)$, whose periods are $1/2$ and $1/3$, respectively.

We then investigated the latent-space dynamics by analyzing a latent vector, $L = (L^{(1)}, \ldots, L^{(12)})\in\mathbb C^{12}$, encoded from the Koopman matrix $\Lambda(t)$. The components of $L$ are divided into two groups according to the moduli $|L^{(i)}|$: vanishing and effective components (gray and pink lines, Fig. \ref{fig:illustrative-model}d). Nine vanishing components decay exponentially to zero, while three effective components maintain moduli close to 1 across the entire time interval. This separation is also reflected in the trajectories of their real and imaginary parts (Fig. \ref{fig:illustrative-model}e): the vanishing components rapidly converge to zero, whereas the effective components exhibit periodic behavior with periods 1, 1/2, and 1/3. These results confirm that, despite the $12$-dimensional latent representation, only three dimensions contribute meaningfully to the dynamics, indicating that the encoder $u$ extracts an intrinsic low-dimensional structure of the system.

To understand the connection between the periodicity of the Koopman matrix entries $\Lambda^{(i)}(t)$ and the effective latent components $L^{(j)}(t)$, we examined their trajectories in the respective spaces (Fig.~\ref{fig:illustrative-model}f). Pairs of $\operatorname{Re}(\Lambda^{(i)}(t))$ plotted against each other trace intricate, entangled closed curves. In contrast, the three effective components of $L(t)$ trace nearly perfect circles in the complex plane. Points corresponding to the same phase $t \pmod{1/6}$ are assigned the same color, revealing that the periodicity is preserved across spaces. This indicates that the encoder $u$, which maps the Koopman space to the latent space, acts as a deformation map: it unravels the complex, entangled curves in the Koopman space into simple circular orbits in the latent space. As a result, KIND successfully represents the original nonlinear non-autonomous dynamics as linear autonomous dynamics in the latent space.

\subsection*{KIND scales to increasingly complex non-autonomous chaotic dynamics}
We next evaluated the performance of KIND on a non-autonomous \textit{chaotic} system, the Duffing oscillator with a periodic driving force, adopted from \cite{riyazi2024hybrid}:
\begin{equation}\label{eq:Duffing-oscillator}
    \begin{aligned}
        \dot x &= y,\\
        \dot y &= \gamma\cos(\omega t)-\delta y+x-x^3,
    \end{aligned}
\end{equation}
where $\gamma=0.37$, $\omega=\frac{\pi}{2}$, and $\delta=0.1$. 
Note that the time-varying driving force term makes the Duffing oscillator exhibit rich and chaotic behavior despite its simple governing equation.

KIND was trained with 1,000 simulated trajectories with initial conditions sampled uniformly from $[-1.5, 1.5]^2$ and a measurement interval of $\Delta t = 0.1$. After training, KIND accurately estimated the trajectory from the initial condition $(x_0, y_0) = (-1, -1)$ (Fig.~\ref{fig:chaotic-example}a). 

We next investigated how the non-autonomous chaotic dynamics is encoded in the Koopman space. Specifically, we visualized heatmaps of the real parts, imaginary parts, and moduli corresponding to the seven Koopman coordinates, $\bm{\xi}_0^{(1)}, \ldots, \bm{\xi}_0^{(7)}$ (Fig.~\ref{fig:chaotic-example}b). This shows that each Koopman coordinate has its own role in encoding finer spatial patterns than in the illustrative example. In other words, several coordinates vary primarily along a particular direction: for instance, $\operatorname{Re}(\bm{\xi}_0^{(2)})$ and $\operatorname{Im}(\bm{\xi}_0^{(2)})$ exhibit gradients along the $y$-axis, while $\operatorname{Re}(\bm{\xi}_0^{(5)})$ varies along the direction $y = x$. Beyond such directional features, the increased complexity of the Duffing dynamics gives rise to coordinates with localized extreme values, as seen in $\operatorname{Im}(\bm{\xi}_0^{(3)})$ and $\operatorname{Re}(\bm{\xi}_0^{(7)})$, which encode the distance from specific points in the state space. Together, these directional and radial patterns enable a fine-grained separation of initial conditions across the state space.

We further evaluated the performance of KIND on the following non-autonomous variant of the Lorenz system, which exhibits more complex dynamics than the Duffing oscillator:
\begin{equation}\label{eq:Lorenz}
    \begin{aligned}
        \dot x&=\sigma(t)(y-x)\\
        \dot y&=x(\rho(t)-z)-y\\
        \dot z&=xy-\beta(t)z
    \end{aligned}
\end{equation}
where $\sigma(t)=10\cdot (1+0.15\sin(\pi t)), \rho(t)=28\cdot (1+0.12\sin(2\pi t))$ and $\beta(t)=\frac{8}{3}\cdot (1+0.1\sin(3\pi t))$. This system evolves rapidly, so that the state changes substantially between consecutive measurements, unlike in the two previous examples. This makes estimating the dynamics between consecutive measurements considerably more challenging.

Nevertheless, KIND accurately estimated the state trajectory after training on 100 trajectories with initial conditions sampled uniformly from $[-2.5, 2.5] \times [-2.5, 2.5] \times [12.5, 17.5]$ (Fig.~\ref{fig:chaotic-example}c). 
Beyond state estimation, the learned Koopman representation reveals how KIND encodes the time-dependent geometric features of the attractor (Fig.~\ref{fig:chaotic-example}d). The real parts, imaginary parts, and moduli of the Koopman coordinates are visualized along the state-space trajectory near the attractor over time, rather than across the full state space at a fixed time, as in~\cite{mezic2016KMD}. For example, $\operatorname{Im}(\bm{\xi}^{(3)}(t))$ and $\operatorname{Re}(\bm{\xi}^{(4)}(t))$ separate the two lobes of the attractor, while $\operatorname{Im}(\bm{\xi}^{(6)}(t))$ encodes the radial structure within the left lobe. These results indicate that KIND can capture the essential structure of highly complex chaotic dynamics, thereby recovering them from relatively scarce training data.

\begin{figure}[tbp]
\centering
\includegraphics[width=0.70\linewidth, height=0.58\textheight, keepaspectratio, page=1]{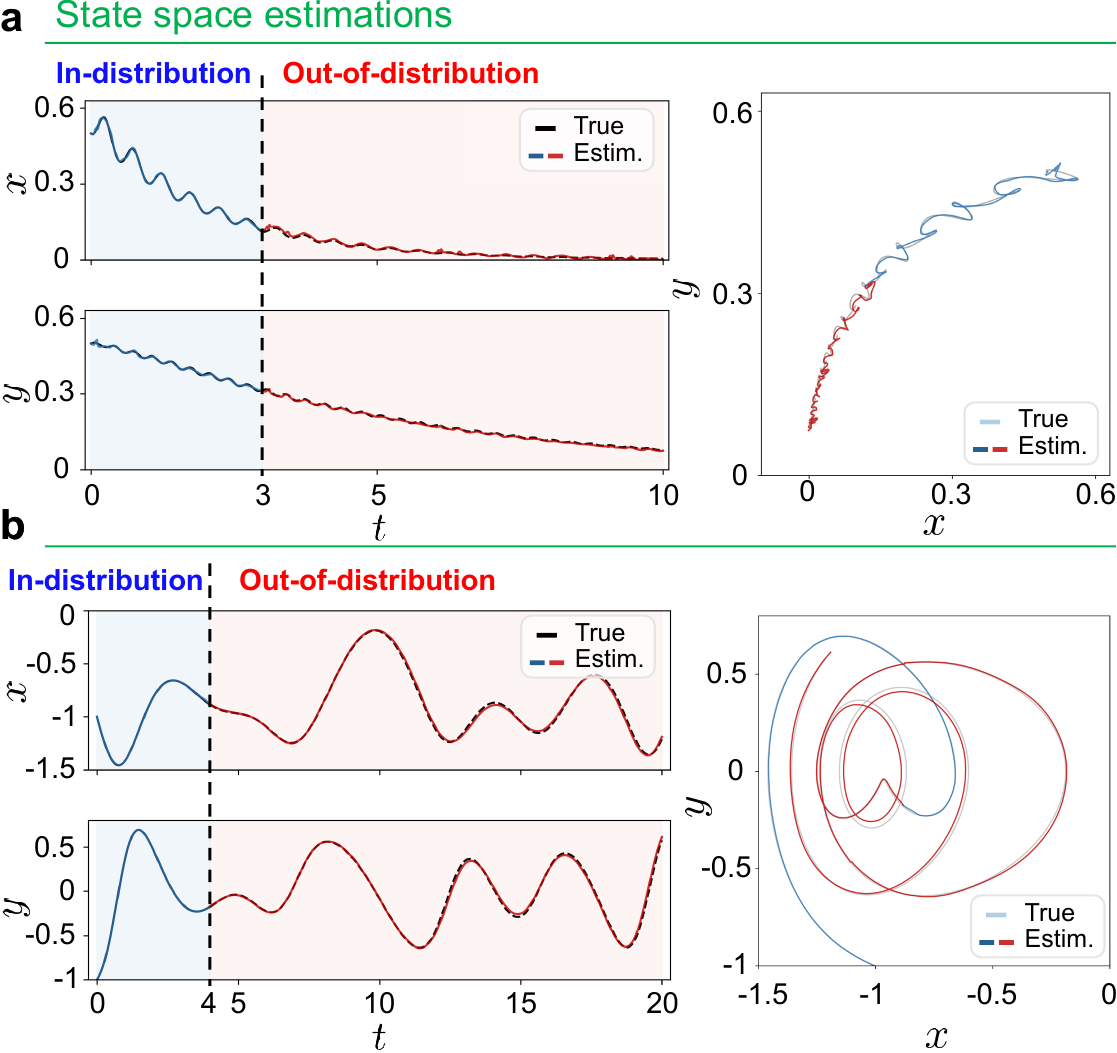}
\caption{\textbf{Estimations for both in-distribution and out-of-distribution time windows.} 
\textbf{(a)} For the illustrative model in~\eqref{eq:illustrative-model}, after KIND is trained on $t \in [0,3]$, it provides accurate estimates over $t \in [0,10]$, spanning both the in-distribution (blue) and out-of-distribution (red) time windows. 
\textbf{(b)} Parallel results for the Duffing oscillator in~\eqref{eq:Duffing-oscillator}, a chaotic system for which long-term estimation is inherently difficult. While KIND is trained only on the in-distribution time window $t \in [0,4]$, it provides accurate estimates up to $t = 20$. This indicates that KIND successfully learns the underlying system dynamics rather than merely fitting the observed trajectories.} \label{fig:in-out-dist}
\end{figure}

\subsection*{KIND estimates non-autonomous dynamics beyond training time windows}
In the preceding experiments, KIND was trained on discrete measurements within a finite time window and produced continuous estimates over the same window. In this in-distribution setting, the estimated trajectories match the true trajectories (Figs.~\ref{fig:illustrative-model} and~\ref{fig:chaotic-example}). We then examined whether this in-distribution performance generalizes to out-of-distribution time windows by training on short-time discrete measurements and evaluating accuracy over a substantially longer time horizon.
We conducted this evaluation on the illustrative example (\eqref{eq:illustrative-model}) and the Duffing oscillator (\eqref{eq:Duffing-oscillator}). Note that the non-autonomous Lorenz system (\eqref{eq:Lorenz}) is excluded, as its transient trajectories occupy a region of state space that differs substantially from the long-time attractor \cite{kuznetsov2020lorenz, sparrow2012lorenz}, making a meaningful out-of-distribution evaluation infeasible \cite{marcus2018deep, xu2020can}.

For the illustrative example (\eqref{eq:illustrative-model}), KIND was trained on discrete measurements up to $T_{\text{train}}=3$ and evaluated over an out-of-distribution time window extending to $T_{\text{end}}=10$. KIND provided accurate estimates in both the in-distribution (blue region; Fig. \ref{fig:in-out-dist}a) and out-of-distribution time windows (red region; Fig. \ref{fig:in-out-dist}a). This successful out-of-distribution estimation is attributable to KIND having learned the periodic structure of the underlying non-autonomous dynamics from the observed discrete measurements (Figs.~\ref{fig:illustrative-model}b--\ref{fig:illustrative-model}f). Specifically, the time-varying parameters $\mu(t)=-0.5+1.5\sin(4\pi t)$ and $\lambda(t)=-0.2+0.5\cos(6\pi t)$ in \eqref{eq:illustrative-model} have periods of $\frac{1}{2}$ and $\frac{1}{3}$, respectively, whose least common period is $1$. This periodicity is captured by the corresponding time-varying Koopman operator, enabling KIND to generalize from a short training window to unseen time windows. This result emphasizes that KIND performs estimations by learning the governing non-autonomous dynamics rather than merely connecting discrete measurements. 

Unlike the illustrative model (\eqref{eq:illustrative-model}), the Duffing oscillator (\eqref{eq:Duffing-oscillator}) exhibits chaotic behavior, which is expected to make estimation over out-of-distribution time windows more challenging. Nevertheless, KIND accurately estimated the state trajectory in both the in-distribution and out-of-distribution time windows (Fig.~\ref{fig:in-out-dist}b). Specifically, we trained KIND with discrete measurements up to $T_{\text{train}}=4$ and performed an out-of-distribution estimation until $T_{\text{end}}=20$. Although the out-of-distribution time window is four times longer than the in-distribution time window, KIND accurately estimated the complex behavior of the chaotic system. This confirms that KIND successfully learned the underlying periodic structure of the non-autonomous dynamics induced by the periodic driving force $\gamma\cos(\omega t)$, whose period is $4$, enabling accurate generalization well beyond the training horizon even for chaotic systems.

\subsection*{KIND achieves high estimation accuracy at comparable computational cost} 
Having demonstrated the capability of KIND on the three example systems, we evaluated its performance against existing methods for continuous-time estimation of non-autonomous dynamics. Specifically, we compared KIND with two baselines: neural ODE introduced in \cite {Chen2018NeuralODE} and TVSINDy introduced in \cite{li2019discovering}, each reflecting a distinct paradigm for continuous-time modeling of non-autonomous systems. The comparison was conducted in terms of estimation accuracy, measured by the mean squared error (MSE), and computational cost, measured by wall-clock time, under the same computational environment (see Materials and Methods for details).

\begin{figure}[tbp]
\centering
\includegraphics[width=0.70\linewidth, height=0.58\textheight, keepaspectratio, page=2]{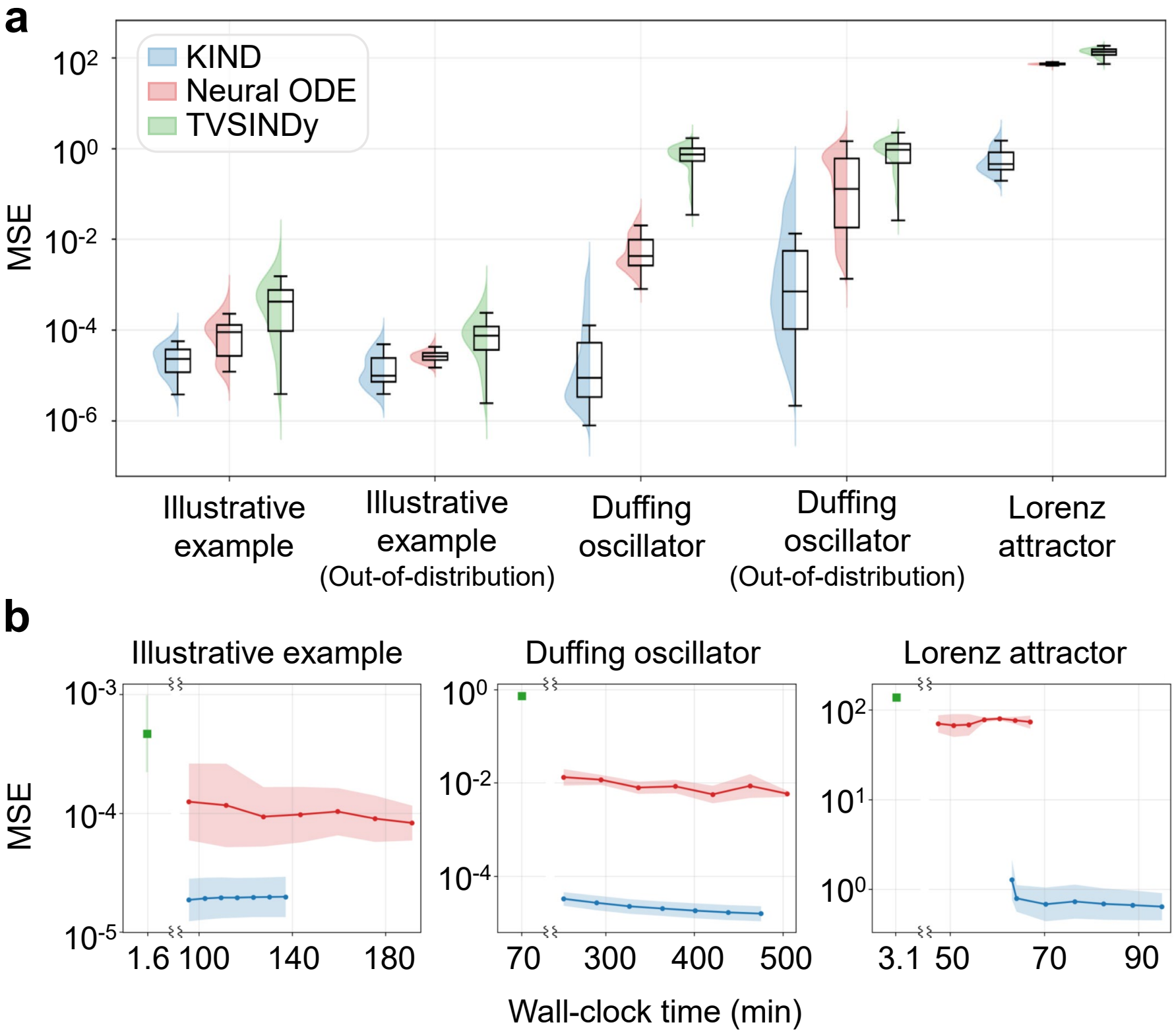}
\caption{\textbf{Performance comparison between KIND, neural ODE, and TVSINDy.} 
\textbf{(a)} Mean squared error (MSE) across five test cases. KIND achieved lower MSEs than neural ODE and TVSINDy in all cases, with the gap widening as a system becomes more complex.
\textbf{(b)} Test MSE versus wall-clock time. KIND yielded lower MSE than neural ODE with comparable (or even shorter) wall-clock times across the tested examples. Although TVSINDy requires less time as neural-network training is not involved, it resulted in higher errors.  
Here, wall-clock time includes data generation, training (or fitting), plotting graphs, and MSE evaluation.}\label{fig:performance-comparison}
\end{figure}

Across all systems, KIND achieved lower MSE than both neural ODE and TVSINDy (Fig.~\ref{fig:performance-comparison}a). The MSE gap widened for the two more complex systems: the Duffing oscillator and the non-autonomous Lorenz system. This indicates that KIND is more suitable for estimating highly complex non-autonomous dynamics. 

The reasons for the high MSEs of neural ODE and TVSINDy differ. Neural ODE captured global trends but failed to resolve fine local patterns (Fig.~\ref{fig:NODE-TVSINDy-Lorenz}a), suggesting that more training data are needed to capture these patterns accurately. TVSINDy, on the other hand, failed to track rapid parameter variations (Fig.~\ref{fig:NODE-TVSINDy-Lorenz}b), as it assumes constant parameters within each local time window (i.e., treating the dynamics as autonomous over short intervals) and thus requires more densely sampled measurements. In contrast, KIND accurately captured both global trends and local patterns from relatively scarce and temporally sparse observations, demonstrating its versatility across a broader range of practical settings.

We next compared estimation accuracy against the wall-clock time required for training or fitting and subsequent estimation (Fig.~\ref{fig:performance-comparison}b). For KIND and neural ODE, iterative neural-network training dominated the computational cost. In contrast, TVSINDy directly fits the observed data without such iterative training, resulting in negligible wall-clock times. KIND achieved lower MSEs than neural ODE with shorter wall-clock times for both the illustrative example and the Duffing oscillator (Fig.~\ref{fig:performance-comparison}b, left and middle). For the non-autonomous Lorenz system, neural ODE terminated training earlier under the early-stopping criterion and required less time, but yielded substantially higher MSEs (Fig.~\ref{fig:performance-comparison}b, right). Together with the accuracy results above, these findings demonstrate that the improved estimation accuracy of KIND cannot be attributed solely to additional computational cost.

\begin{figure}[tbp]
\centering
\includegraphics[width=0.95\linewidth, height=0.58\textheight, keepaspectratio, page=6]{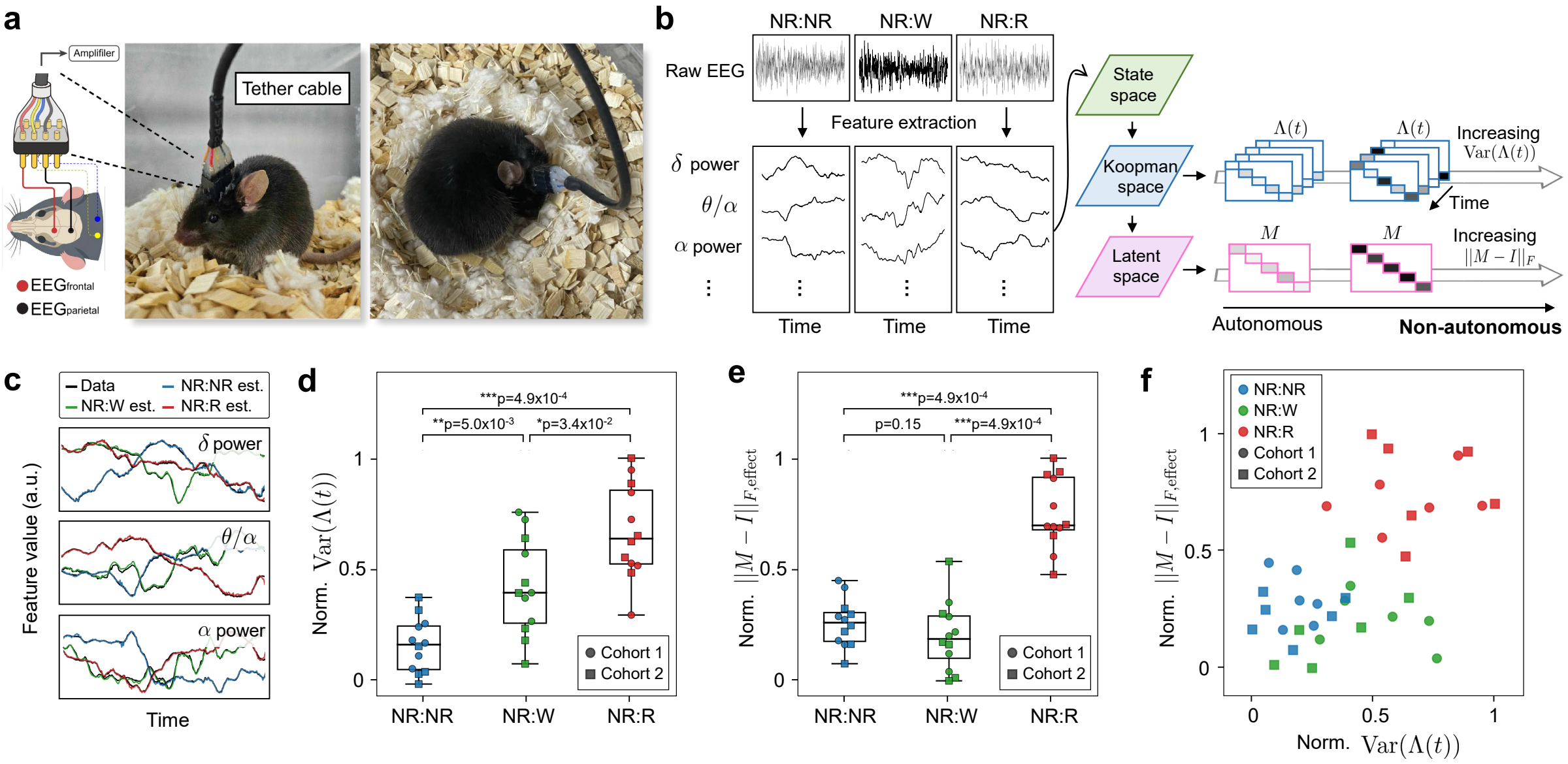}
\caption{\textbf{KIND identifies distinct non-autonomy in electroencephalogram (EEG) dynamics across sleep-state conditions: sustained NREM sleep (NR:NR), NREM-to-wakefulness (NR:W), and NREM-to-REM (NR:R).} 
\textbf{(a)} EEG electrode and tether schematic alongside representative photographs demonstrating free movement and natural sleep positions. The blue and yellow dashed lines indicate electromyogram leads used for sleep staging.
\textbf{(b)} Raw EEG recordings are represented as 50 feature time series and analyzed using KIND to obtain time-varying Koopman matrices $\Lambda(t)$ and a latent evolution matrix $M$. Temporal variation in $\Lambda(t)$ and departure of $M$ from the identity provide complementary indicators of non-autonomy in the learned dynamics.
\textbf{(c)} Observed values (black) of three representative EEG features and KIND reconstructions for the NR:NR (blue), NR:W (green), and NR:R (red) segments. 
\textbf{(d)} Temporal variability of the Koopman eigenvalues, quantified by $\operatorname{Var}(\Lambda(t))$, increased progressively across segment types, from NR:NR to NR:W to NR:R transitions. Each dot represents the median within an individual mouse, and circles and squares indicate two cohorts with identical experimental conditions. 
\textbf{(e)} Frobenius distances $\lVert M-I\rVert_{F,\mathrm{effect}}$, calculated over effective latent components, were significantly higher in NR:R while NR:NR and NR:W showed similar values. In (d,e), two-sided Wilcoxon signed-rank tests on within-mouse medians for each segment type were performed.
\textbf{(f)} Joint distribution of the two measures, with Koopman eigenvalue variability on the horizontal axis and latent Frobenius distance on the vertical axis. The consistency within each transition type and between the two cohorts indicates the robustness and precision of the results obtained by KIND.}\label{fig:eeg}
\end{figure}

\subsection*{KIND captures non-autonomy underlying mouse EEG dynamics during sleep-state transitions}
Beyond the numerical experiments, we applied KIND to mouse EEG recordings to examine whether and how the latent governing rules underlying EEG dynamics change across three sleep-state conditions: sustained NREM sleep (NR:NR), NREM-to-wakefulness (NR:W), and NREM-to-REM (NR:R). We analyzed 1,723 EEG segments, each 16~s long, recorded using chronically implanted electrodes from 12 wild-type mice in two cohorts collected approximately five years apart (Fig.~\ref{fig:eeg}a; Materials and Methods). Each NR:W and NR:R segment spanned 8~s before and after the transition, whereas NR:NR segments were drawn from uninterrupted NREM sleep. Following \cite{li2025falling}, we represented each segment as a 50-dimensional state trajectory constructed from EEG features including relative spectral band powers, peak band frequencies, temporal coherence, cross-frequency phase-amplitude coupling, and the canonical time-series characteristics (\emph{catch22}) (Fig.~\ref{fig:eeg}b, left)~\cite{lubba2019catch22}. Each trajectory was used to train an individual KIND model.

In each model, the time-varying matrix $\Lambda(t)$ governs the evolution of the learned Koopman coordinates. The model encodes $\Lambda(t)$ as a latent trajectory that evolves under the constant matrix $M$ (Fig.~\ref{fig:eeg}b, right).
This hierarchy provides two complementary views of non-autonomy in the learned representation. Temporal fluctuations in $\Lambda(t)$, quantified by $\operatorname{Var}(\Lambda(t))$, characterize how strongly the Koopman dynamics vary over time, whereas the distance $\lVert M-I\rVert_{F,\mathrm{effect}}$ summarizes the departure of the latent evolution map from the identity, which corresponds to autonomous dynamics (see Materials and Methods for details).

We first confirmed that KIND accurately reconstructed all feature time series, among which representative examples (i.e., $\delta$ power, $\theta/\alpha$, and $\alpha$ power) are depicted in Fig.~\ref{fig:eeg}c. These reconstructions indicate that KIND offers reliable performance for real-world data, allowing us to examine how EEG dynamics encode brain states in the Koopman and latent spaces.

On this basis, we next investigated how the learned Koopman and latent dynamics differed across the three sleep-state conditions. First, the temporal variability of the Koopman eigenvalues, $\operatorname{Var}(\Lambda(t))$, which indicates the strength of non-autonomy, increased from NR:NR to NR:W to NR:R transitions (Fig.~\ref{fig:eeg}d). Second, the normalized Frobenius distance of the latent matrix $M$ from $I$, $\lVert M-I\rVert_{F,\mathrm{effect}}$, which reflects the change in high-level organization, showed a significantly greater value for NR:R than for either NR:NR or NR:W, with no significant difference between NR:NR and NR:W (Fig.~\ref{fig:eeg}e). Jointly, these two measures revealed distinct patterns across the three sleep-state conditions (Fig.~\ref{fig:eeg}f). Notably, these patterns were consistent across two cohorts recorded approximately five years apart, supporting the robustness of KIND across cohorts. Together, these results suggest that the hierarchical representations encoded by KIND may reflect macroscopic reorganization of brain states across sleep-state transitions.

\subsection*{Hierarchical representations encoded by KIND reflect reorganization of cortical activity during sleep-state transitions}
\begin{figure}[tbp]
\centering
\includegraphics[width=0.70\linewidth, height=0.58\textheight, keepaspectratio, page=7]{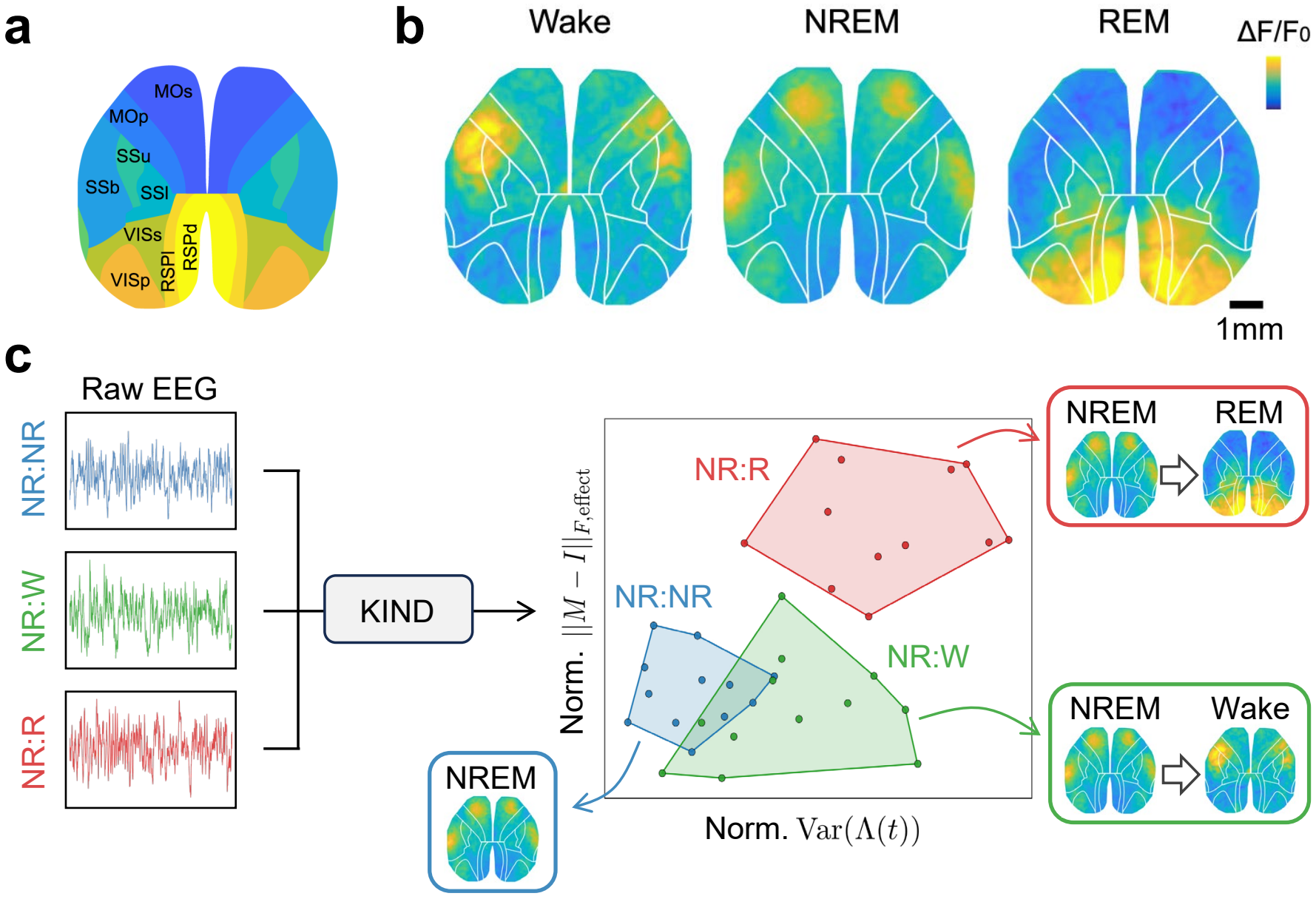}
\caption{\textbf{KIND-derived non-autonomy reflects cortical activity reorganization during sleep-state transitions.}
\textbf{(a)} Atlas of the mouse dorsal cortex used to align the calcium images. Labels identify motor areas MOs (secondary motor cortex) and MOp (primary motor cortex), somatosensory areas SSb (barrel field), SSu (upper limb), and SSl (lower limb), visual areas VISp (primary visual cortex) and VISs (visual association cortex), and retrosplenial areas RSPd (dorsal) and RSPl (lateral).
\textbf{(b)} Representative calcium activity maps during each sleep stage. 
\textbf{(c)} From raw EEG signals, KIND characterizes non-autonomy of each transition type. This pattern reflects transition-specific cortical activity reorganization. The cortex-wide calcium images were adapted from Fig.~1 of Wang et al.~\cite{wang2022rem} under the CC BY 4.0 license.}\label{fig:summary}
\end{figure}

To examine the biological relevance of the hierarchical representations of EEG signals, we compared them with cortex-wide calcium imaging patterns across the sleep-state conditions (Fig.~\ref{fig:summary}a,b)~\cite{wang2022rem}. REM sleep exhibited a distinct spatiotemporal pattern of cortical activity, with greater activity in occipital regions, including the retrosplenial and visual cortices, than wakefulness and NREM sleep (Fig.~\ref{fig:summary}b). More importantly, during NR:R transitions, cortical activity undergoes pronounced spatiotemporal reorganization between posterior- and anterior-dominant patterns, whereas such reorganization is not observed during NR:W transitions (Fig.~\ref{fig:summary}b)~\cite{wang2022rem}. These distinct sleep-state-dependent spatiotemporal patterns of global cortical activity are consistent with the KIND results (Fig.~\ref{fig:summary}c). This suggests that KIND may provide an EEG-based dynamical proxy for cortical activity reorganization during sleep-state transitions.

\FloatBarrier
\section{Discussion}
We developed KIND as a representation learning tool for identifying nonlinear, non-autonomous dynamics, without requiring prior knowledge of time-varying inputs or governing equations. The central idea is to progressively simplify the dynamics through a hierarchical autoencoder: nonlinear, non-autonomous dynamics in the state space are first represented as linear, non-autonomous dynamics in the Koopman space, after which the evolution of the time-varying Koopman matrices is itself embedded into linear, autonomous latent dynamics. These hierarchical embeddings, grounded in Koopman operator theory, effectively represent the underlying dynamical structure, thereby enabling KIND to reliably reconstruct continuous trajectories. We demonstrated the performance of KIND using the illustrative example (Fig.~\ref{fig:illustrative-model}a), the Duffing oscillator (Fig.~\ref{fig:chaotic-example}a), and the non-autonomous variant of the Lorenz attractor (Fig.~\ref{fig:chaotic-example}c). KIND maintained its estimation accuracy even when trained on relatively scarce data (Figs.~\ref{fig:illustrative-training-trajectories}, \ref{fig:duffing-training-trajectories}, and \ref{fig:lorenz-training-trajectories}) and sparse temporal sampling (Fig.~\ref{fig:MSE-sampling-interval}).

Beyond data-driven surrogate modeling, the hierarchical representations learned by KIND may provide a basis for uncovering interpretable dynamical structures underlying non-autonomous dynamics. In particular, identifying Koopman eigenfunctions from these representations may reveal previously hidden symmetries and conservation laws, given the connection between conserved eigenfunctions and conservation laws through a generalized Noether theorem~\cite{lusch2018deep, kaiser2018discovering}. Extending KIND in this direction could facilitate the discovery of interpretable dynamical structures in complex systems, particularly in neuroscience~\cite{raut2025arousal}, fluid dynamics~\cite{lusch2018deep}, and epidemiology~\cite{mezic2024koopman}, where observations are abundant but the underlying dynamics and time-varying influences often remain elusive.

The capability of KIND to interpret non-autonomy of dynamics is demonstrated by our mouse EEG results (Figs.~\ref{fig:eeg} and \ref{fig:summary}). Specifically, KIND identified distinct non-autonomy signatures of EEG dynamics across sleep-state transitions (Fig.~\ref{fig:eeg}f). This suggests that the underlying brain state reflected in cortical activity patterns may be differently organized depending on transition type. This is supported by cortex-wide calcium imaging (Fig.~\ref{fig:summary}). Indeed, during NR:R transitions, cortical activity patterns fluctuate between posterior- and anterior-dominant states, whereas such spatiotemporal reorganization is not observed during NR:W transitions~\cite{wang2022rem}. Thus, the global organization of cortical activity appears to differ more markedly between NR:NR and NR:R than between NR:NR and NR:W (see Fig.~6 in Wang et al.~\cite{wang2022rem}), consistent with the higher-level reorganization identified by KIND during NR:R (Fig.~\ref{fig:eeg}e). Interestingly, such cortical reorganization may not merely be a consequence of sleep-state switching but may actively contribute to it, as optogenetic manipulation of cortical activity has been shown to modulate sleep-state transitions (see Fig.~7 in Wang et al.~\cite{wang2022rem}). Together, KIND's hierarchical non-autonomy may serve as a macroscopic dynamical proxy for transition-specific cortical reorganization linked to sleep-state switching.

Recent studies have characterized sleep-state transitions by assuming specific dynamical models. The wake-to-sleep transition has been described as a bifurcation process with a critical tipping point~\cite{li2025falling} and as a stochastic bistable process driven by sleep pressure and intrinsic fluctuations~\cite{hu2026learning}. In contrast, KIND learns the evolving dynamics directly from EEG features without assuming an underlying transition mechanism or time-varying physiological inputs, offering a flexible approach to complex and heterogeneous transitions, including the progressive and asynchronous NR:R transition across cortical regions in humans~\cite{peter2023regional}.

A central goal in artificial intelligence (AI) for science and engineering is to elevate it from a computational tool to a collaborator by translating learned representations into interpretable knowledge. One promising strategy is to discover governing equations from learned representations~\cite{vinuesa2026explainable}. In this direction, integrating KIND with SINDy~\cite{brunton2016SINDy, champion2019data} could enable the discovery of parsimonious governing equations from the hierarchical representations learned by KIND. Such an extension could help move AI-driven modeling from trust by performance toward trust by understanding, thereby advancing the role of AI in generating interpretable scientific hypotheses and supporting decision making.

KIND has several limitations that motivate future work. As KIND relies on Hankel matrix construction during training (see Materials and Methods), identifying dynamics near the end of an observation window requires measurements extending beyond the target time interval. When such measurements are unavailable, the required Koopman matrices could instead be predicted using a Koopman-latent autoencoder (i.e., $u$ and $v$ in Fig.~\ref{fig:schematic}) trained without these end-of-window measurements (Fig.~\ref{fig:eigenvalue-extrapolation}). In addition, KIND assumes that the temporal evolution of the time-varying Koopman matrices admits an effective finite-dimensional Koopman representation. This assumption may become restrictive for strongly aperiodic non-autonomy, potentially leading to growing latent modes and degraded long-term estimation. This issue could be addressed by extending KIND from its current two-stage embedding to an adaptive-depth hierarchy that progressively simplifies non-autonomy according to its complexity~\cite{kang2024adaptive}. 

Another limitation is the robustness of KIND to measurement noise, as noise in the state space can propagate through the hierarchical embeddings and compromise the identification of the underlying dynamical structure~\cite{champion2019data}. In practice, this limitation can be mitigated by constructing robust feature representations from raw measurements before applying KIND, as in Fig.~\ref{fig:eeg}b following~\cite{li2025falling}. Moreover, incorporating denoising preprocessing~\cite{hamilton2016ensemble} or explicitly modeling measurement noise within the learning framework~\cite{hao2025deep} could further improve the robustness of KIND to noisy observations.

Advances in deep neural network architectures and scaling have enabled AI to achieve remarkable predictive performance~\cite{vaswani2017attention}, yet robust generalization from limited data and under distribution shifts remains challenging~\cite{kejriwal2024challenges, zhai2025learning}. Addressing this challenge may require appropriate inductive biases that constrain learning toward structured and generalizable representations. Indeed, recent efforts have incorporated physics-informed inductive biases into modern deep neural network architectures~\cite{karniadakis2021physics}; PINNsFormer, for instance, integrates physical constraints into a transformer-based framework~\cite{zhao2024pinnsformer}. However, such approaches typically rely on known governing equations~\cite{kutz2023machine,gaskin2023neural}, whereas scientific reasoning often seeks to infer underlying rules from observations. Hierarchical representation learning based on Koopman operator theory may offer a complementary direction by progressively abstracting complex dynamics into simpler representations, similar to how humans abstract complex observations for scientific reasoning.

\section{Materials and Methods}
\subsection*{Koopman identification of non-autonomous dynamics}
A KIND model is constructed in three stages. First, a sequence of time-varying Koopman matrices is identified from discrete trajectory measurements. Second, the evolution of these matrices is learned in a latent space. Third, a state-space encoder and decoder are trained so that trajectories can be estimated continuously from a single initial condition. In this section, we describe each stage in detail below. 

Following TVERA~\cite{majji2010TVERA, gueho2021time}, we construct a Hankel-like matrix $H_k$ at each time index by stacking $p$ successive measurements across an ensemble of trajectories sampled at $t_k=k\Delta t$. A truncated singular value decomposition yields the factorization $H_k\approx O_kX_k$, providing a low-dimensional realization of the measured dynamics (see SI Appendix for details).
The one-step evolution is estimated by least squares, $\hat A_k=X_{k+1}X_k^\dagger$, and is then corrected for the time-varying coordinate system using
\begin{equation}
  \tilde A_k = O_k^\dagger O_{k+1}\hat A_k .
\end{equation}
The eigenvalues of $\tilde A_k$ are used as the diagonal entries of the time-varying Koopman matrices $\Lambda_k$.

KIND next learns the temporal evolution of $\Lambda_k$ through a second autoencoder (Fig.~\ref{fig:schematic}b). Specifically, the complex diagonal entries of $\Lambda_k$ are represented by concatenating their real and imaginary parts and are passed through a fully connected encoder $u$ and decoder $v$. The latent variable $L_k=u(\Lambda_k)$ evolved according to $L_{k+1}=ML_k$ where $M$ is a trainable matrix.

The loss for this $\Lambda$ autoencoder is designed to impose three constraints, following the common structure of Koopman autoencoder objectives~\cite{lusch2018deep,champion2019data}. The reconstruction loss makes $v$ invert $u$ on the sequence of Koopman matrices,
\begin{equation}
  \mathcal L_{\mathrm{rec}}
  =
  \left\|v(u(\Lambda_k))-\Lambda_k\right\|_2^2 .
\end{equation}
The prediction loss requires the autonomous latent evolution to reproduce the future Koopman matrices after decoding,
\begin{equation}
  \mathcal L_{\mathrm{pred}}
  =
  \sum_{\ell=1}^{q}
  \left\|v(M^\ell u(\Lambda_k))-\Lambda_{k+\ell}\right\|_2^2 .
\end{equation}
The linearity loss acts directly in the latent space and enforces consistency between the evolved latent variable and the encoded future matrices,
\begin{equation}
  \mathcal L_{\mathrm{lin}}
  =
  \sum_{\ell=1}^{q}
  \left\|M^\ell u(\Lambda_k)-u(\Lambda_{k+\ell})\right\|_2^2 .
\end{equation}
These terms were combined as
\begin{equation}
  \begin{aligned}
    \mathcal L_{\Lambda}
    &=
    \mathcal L_{\mathrm{rec}}
    +
    \mathcal L_{\mathrm{pred}}
    +
    \omega_{\mathrm{lin}}\mathcal L_{\mathrm{lin}}.
  \end{aligned}
\end{equation}
In practice, the first two terms are implemented as a single rollout reconstruction over the window $\Lambda_k,\ldots,\Lambda_{k+q}$, where the first decoded element gives $\mathcal L_{\mathrm{rec}}$ and the remaining decoded elements give $\mathcal L_{\mathrm{pred}}$ (see SI Appendix for training details). Regularization is implemented through AdamW weight decay~\cite{loshchilov2018decoupled}. Eigenvalues with very small moduli are clamped before training to avoid numerical instabilities in the logarithm used for continuous-time reconstruction.

After training the $\Lambda$ autoencoder, KIND generates Koopman dynamics at arbitrary times. For $t\in[t_k,t_{k+1}]$, the local fractional index $s=(t-t_k)/(t_{k+1}-t_k)$ is used to compute $M^s u(\Lambda_k)$, and decoding yields the diagonal matrix of discrete-time multipliers $\widetilde{\Lambda}(t)$. These multipliers are converted into continuous-time rates as
\begin{equation}
  \Lambda(t)=\frac{\log \widetilde{\Lambda}(t)}{t_{k+1}-t_k},
\end{equation}
where the unwrapped complex logarithm is applied to each diagonal entry. The Koopman coordinates then evolve according to
\begin{equation}
  \dot{\bm\xi}(t)=\Lambda(t)\bm\xi(t).
\end{equation}

The final stage trains a state-space encoder and decoder. The initial embedding $\psi$ maps the initial state $\mathbf x_0$ to the initial Koopman coordinate $\bm\xi(0)$, and the inverse embedding $\phi$ maps the evolving coordinate and time back to the state, $(\bm\xi(t),t)\mapsto\hat{\mathbf x}(t)$. These two networks are trained jointly using the estimation loss
\begin{equation}
  \mathcal L_{\mathrm{est}}
  =
  \sum_i\sum_k
  \left\|
  \phi(\bm\xi_i(t_k),t_k)-\mathbf x_i(t_k)
  \right\|_2^2 ,
\end{equation}
with regularization implemented through AdamW weight decay~\cite{loshchilov2018decoupled}. Here, $\bm\xi_i(t)$ is obtained from the encoder output $\bm\xi_i(0)=\psi(\mathbf x_i(0))$ and the learned continuous Koopman dynamics. The training process uses windows of trajectory segments to reduce memory cost while preserving temporal structure. Once trained, KIND estimates a trajectory by applying $\psi$ to a single initial condition, integrating the learned Koopman-coordinate equation, and applying $\phi$ at the requested times.

\subsection*{Numerical experiments}
All numerical systems were simulated with a fourth-order Runge--Kutta method using a dense time step of $\Delta t_{\mathrm{sim}}=10^{-4}$. Training measurements were obtained by subsampling this dense trajectory at $\Delta t=0.1$. Initial conditions were sampled uniformly from the specified ranges, and a separate fixed initial condition was used for the trajectory visualized in each example (see SI Appendix for additional numerical settings).

For the illustrative example in \eqref{eq:illustrative-model}, KIND was trained on 36 trajectories with initial conditions sampled from $[0,1]^2$. The simulation window was chosen long enough to support the Hankel construction over the reported training interval, and the trajectory shown in Fig.~\ref{fig:illustrative-model} used $\mathbf x_0=(0.5,0.5)$. The Hankel depth was $p=7$, and the retained rank was 3.

For the periodically forced Duffing oscillator in \eqref{eq:Duffing-oscillator}, KIND was trained on 1000 trajectories with initial conditions sampled from $[-1.5,1.5]^2$. The reported simulations used $\gamma=0.37$, $\omega=\pi/2$, and $\delta=0.1$, with the visualized trajectory initialized at $(-1,-1)$. The Hankel depth was $p=30$, and the retained rank was 7.

For the non-autonomous Lorenz system in \eqref{eq:Lorenz}, KIND was trained on 100 trajectories with initial conditions sampled from $[-2.5,2.5]\times[-2.5,2.5]\times[12.5,17.5]$. The visualized trajectory used $\mathbf x_0=(0.5,0.5,15.5)$. The Hankel depth was $p=30$, and the retained rank was 7.

Out-of-distribution estimation was evaluated by training KIND on a finite time window and continuing the learned dynamics beyond that window. For the illustrative example, the model was trained up to $T_{\mathrm{train}}=3$ and evaluated up to $T_{\mathrm{end}}=10$. For the Duffing oscillator, the model was trained up to $T_{\mathrm{train}}=4$ and evaluated up to $T_{\mathrm{end}}=20$. The extrapolation protocol used the periodicity of the learned non-autonomous dynamics to continue the Koopman evolution beyond the training horizon (see SI Appendix, Section~\ref{sec:numerical-implementation} for details).

\subsection*{Baseline methods and evaluation}
KIND was compared with neural ODE and TVSINDy as representative continuous-time methods for learning non-autonomous dynamics from data. All methods were trained or fitted on the same sampled trajectories and evaluated against trajectories generated on the dense simulation grid. Detailed baseline architectures, training and fitting settings, and hyperparameters are provided in the SI Appendix (Tables~\ref{tab:neuralODE-hyperparameters} and~\ref{tab:TVSINDy-hyperparameters}).

Estimation accuracy was quantified by the mean squared error,
\begin{equation}
  \mathrm{MSE}
  =
  \frac{1}{Nd}
  \sum_{k=1}^{N}
  \left\|
  \hat{\mathbf x}(t_k)-\mathbf x(t_k)
  \right\|_2^2 ,
\end{equation}
where $d$ is the state dimension and the average is taken over the evaluation time grid. We report errors both on the sampled measurement grid and on the dense simulation grid with $\Delta t_{\mathrm{eval}}=10^{-4}$, after training or fitting each method on data sampled at $\Delta t_{\mathrm{data}}=10^{-1}$. 

Wall-clock time was measured for the full analysis workflow, including data generation, model training or fitting, trajectory evaluation, plotting, and metric calculation. All timing comparisons were performed under the same computational environment equipped with two Intel Xeon 6530P processors, an NVIDIA RTX PRO 6000 Blackwell Server Edition, and 640 GB of DDR5-5600 memory. For each simulation, 8 of the 64 available CPU cores and the entire GPU were utilized.

\subsection*{Mouse EEG data collection}
Twelve male C57BL/6N mice (six each from Cohort 1 [2019] and Cohort 2 [2024]) aged 12–14 weeks were bred and housed under controlled conditions at 23 ± 2 °C and 55 ± 5\% humidity and maintained on a 12-h light:12-h dark cycle with a white fluorescent lamp as the light source. Food and water were provided ad libitum. All animal experimental procedures were approved by the Institutional Animal Care and Use Committee of the University of Tsukuba (protocol ID \#18-0094) and conducted in accordance with its guidelines.

Mouse EEG and electromyogram (EMG) data were collected using chronically implanted EEG/EMG electrodes following previously established procedures~\cite{miyoshi2019methodology, iwasaki2021protocol, kim2022kinase, nakata2025partial}. Briefly, electrodes were surgically implanted under isoflurane anesthesia, with EEG electrodes positioned on the skull and EMG wires inserted into the neck extensor muscles. Following recovery from surgery and habituation to the recording environment, EEG/EMG signals were continuously recorded from freely moving mice. EEG signals were amplified and band-pass filtered between 0.5 and 100 Hz and digitized at a sampling rate of 250 Hz. Sleep states were determined from the simultaneously recorded EEG and EMG signals using 4-second epochs classified as wakefulness, NREM sleep, or REM sleep. 

From the EEG recordings, 1,723 segments of 16~s each met the eigenvalue continuity criterion described in the SI Appendix, Section~\ref{sec:eeg-implementation}, comprising 590 NR:NR, 670 NR:W, and 463 NR:R segments.

\subsection*{Application to mouse EEG data}
We adapted the 50-feature set used in the first cohort of Li et al.~\cite{li2025falling} to single-channel mouse EEG recordings. We computed the features from the 250-Hz signal in 6-s windows centered at 0.04-s intervals. The resulting feature vectors defined the observed state $\mathbf{x}(t_k)\in\mathbb{R}^{50}$ at 25~Hz (see SI Appendix, Section~\ref{sec:eeg-features} for feature extraction and standardization). 
TVERA was applied to these multivariate trajectories to estimate time-varying Koopman eigenvalues, which formed the diagonal entries of the Koopman matrices. We trained the Koopman-matrix autoencoder (i.e., $u$ and $v$ in Fig.~\ref{fig:schematic}) on the eigenvalue sequences to model their temporal evolution, followed by the state-space encoder and decoder to reconstruct the feature trajectories from the learned Koopman dynamics.

We denote the temporal variability of the Koopman eigenvalues by $S_\Lambda$ (labeled $\operatorname{Var}(\Lambda(t))$ in Fig.~\ref{fig:eeg}). For each EEG segment, we calculated $S_\Lambda$ as the mean of the temporal standard deviations of the two matched eigenvalues,
\[
  S_\Lambda
  = \frac{1}{2}\sum_{j=1}^{2}
    \sqrt{\frac{1}{N_t}\sum_{k=1}^{N_t}
    \left|\lambda^{(j)}(t_k)-\bar{\lambda}^{(j)}\right|^2},
\]
where $N_t$ is the number of time points at which the eigenvalues were estimated and $\bar{\lambda}^{(j)}$ is the temporal mean of the $j$th eigenvalue within the segment. We computed $S_\Lambda$ on the original eigenvalue scale before preprocessing for the autoencoder.

For each trained EEG model, we evaluated the latent evolution matrix in complex diagonal form, $M=\operatorname{diag}(m_1,\ldots,m_l)$. Motivated by the separation between persistent and vanishing latent components in the illustrative example (Fig.~\ref{fig:illustrative-model}d,e), we defined the set of effective components using a lower threshold on the multiplier modulus:
\begin{equation}
\mathcal E=\left\{j:|m_j|>0.95\right\}.
\end{equation}
This criterion was applied separately to each model and was the same for all three conditions.

We calculated the normalized Frobenius distance using only the effective components. For $N_{\mathrm{effect}}=|\mathcal E|>0$, the normalized distance was defined as
\begin{equation}
\lVert M-I\rVert_{F,\mathrm{effect}}
=
\frac{\lVert M_{\mathcal E}-I_{N_{\mathrm{effect}}}\rVert_F}
{N_{\mathrm{effect}}}
=
\frac{1}{N_{\mathrm{effect}}}
  \sqrt{\sum_{j\in\mathcal E}|m_j-1|^2},
\end{equation}
where $M_{\mathcal E}=\operatorname{diag}(m_j:j\in\mathcal E)$ and $I_{N_{\mathrm{effect}}}$ is the identity matrix of the corresponding dimension. 

\section*{Data, Materials, and Software Availability}
\addcontentsline{toc}{section}{Data, Materials, and Software Availability}
The code used to implement KIND and reproduce the analyses presented in this study will be available on GitHub upon publication. The data supporting the findings of this study are available from the corresponding authors upon reasonable request.

\section*{Acknowledgments}
\addcontentsline{toc}{section}{Acknowledgments}
This work was supported by grants to D.W.K. from the National Research Foundation of Korea [RS-2025-00561696, RS-2025-02215354, RS-2026-25522728, RS-2026-25512726, RS-2026-25609011, and RS-2026-25613293], the Korea Basic Science Institute [RS-2026-25500300], Kaifo Holdings Co., Ltd., the Korean subsidiary of Formosa Biotechnology Co., Ltd., a member of the Formosa Group, Taiwan [G01260187], and the KAIST Start-up Research Fund [G04240060]. 
H.H. was supported by a KIAS Individual Grant [AP111101] via the Center for Artificial Intelligence and Natural Sciences at Korea Institute for Advanced Study.
During the preparation of this work, the authors used ChatGPT (OpenAI) and Claude (Anthropic) for assistance with language editing and code implementation. 
The authors reviewed and edited the output as needed and take full responsibility for the content of the published article.

\section*{Author Contributions}
\addcontentsline{toc}{section}{Author Contributions}
G.R., H.H., and D.W.K. designed the research, developed the methodology, analyzed the data, and generated the computational results. H.L., H.F., M.Y., and S.J.K. contributed to experimental data collection. All authors wrote the manuscript.

\section*{Competing Interests}
\addcontentsline{toc}{section}{Competing Interests}
The authors declare no competing interests.

\renewcommand{\bibfont}{\small}
\setlength{\bibsep}{0.3em}
\bibliographystyle{unsrtnat}
\bibliography{references}

\clearpage
\makeatletter
\let\@seccntformat\standardseccntformat
\makeatother
\setcounter{section}{0}
\setcounter{equation}{0}
\setcounter{figure}{0}
\setcounter{table}{0}
\renewcommand{\thefigure}{S\arabic{figure}}
\renewcommand{\thetable}{S\arabic{table}}
\renewcommand{\theHsection}{supp.\arabic{section}}
\renewcommand{\theHequation}{supp.\arabic{equation}}
\renewcommand{\theHfigure}{supp.\arabic{figure}}
\renewcommand{\theHtable}{supp.\arabic{table}}

\part*{Supplementary Information}
\addcontentsline{toc}{part}{Supplementary Information}

\section{Theoretical background}

In this section, we provide the theoretical background of Koopman identification of non-autonomous dynamics (KIND). Specifically, we explain how KIND estimates time-varying Koopman matrices from sampled trajectories, and under what conditions its reconstruction errors remain controlled between measurements. To this end, we first describe the time-varying eigensystem realization algorithm (TVERA)~\cite{majji2010TVERA} together with its coordinate correction, and then derive error bounds for the reconstructed Koopman matrices and state trajectories.

\subsection{Time-varying eigensystem realization algorithm (TVERA)}\label{sec:TVEREA1}
The first step of KIND is to estimate a sequence of linear evolution matrices from discrete trajectory measurements. For this, we adopt the free-response ensemble construction of TVERA~\cite{majji2010TVERA}, in which the columns of a Hankel-like matrix consist of the responses measured from different initial conditions. The coordinate transformations developed in TVERA also underlie its application to finite-dimensional Koopman approximations~\cite{gueho2021time}. Below, we derive this ensemble construction, state the rank conditions that it requires, and explain how the coordinate alignment affects the estimated spectra.

\subsubsection{Realization from finite trajectory data}
Let us consider an ensemble of measurements $\{\mathbf x_i^{(j)}\}_{i=1,\ldots,P;\,j=1,\ldots,Q}$, where each $\mathbf x_i^{(j)}\in\mathbb R^n$ is sampled at the same time $t_i$ across trajectories. To derive the realization relations, we suppose that these measurements admit the finite-dimensional linear time-varying representation
\begin{equation}\label{eq:LTV-2}
  \begin{aligned}
    z_{k+1}^{(j)}&=A_kz_k^{(j)},\\
    \mathbf x_k^{(j)}&=C_kz_k^{(j)},
  \end{aligned}
\end{equation}
with a fixed state dimension $r$. Here, the matrices $A_k\in\mathbb R^{r\times r}$ and $C_k\in\mathbb R^{n\times r}$ are shared across all trajectories, while the initial states may differ from one trajectory to another. We note that the existence of an exact finite-dimensional representation is assumed for the sake of this derivation. Even when such a representation is unavailable, the same construction still yields a reduced approximation of the data.

By recursive substitution, we obtain
\begin{equation}\label{eq:recurrence}
  \mathbf x_{k+\ell}^{(j)}
  =C_{k+\ell}A_{k+\ell-1}\cdots A_kz_k^{(j)}.
\end{equation}
Hence, stacking $p$ successive measurements from $q\le Q$ trajectories leads to the Hankel-like matrix
\begin{equation}\label{eq:finite-hankel}
  H_k^{(p,q)}=
  \begin{pmatrix}
    \mathbf x_k^{(1)}&\mathbf x_k^{(2)}&\cdots&\mathbf x_k^{(q)}\\
    \mathbf x_{k+1}^{(1)}&\mathbf x_{k+1}^{(2)}&\cdots&\mathbf x_{k+1}^{(q)}\\
    \vdots&\vdots&\ddots&\vdots\\
    \mathbf x_{k+p-1}^{(1)}&\mathbf x_{k+p-1}^{(2)}&\cdots&\mathbf x_{k+p-1}^{(q)}
  \end{pmatrix}
  =O_kZ_k,
\end{equation}
where
\begin{equation}
  O_k=
  \begin{pmatrix}
    C_k\\
    C_{k+1}A_k\\
    \vdots\\
    C_{k+p-1}A_{k+p-2}\cdots A_k
  \end{pmatrix},
  \qquad
  Z_k=
  \begin{pmatrix}z_k^{(1)}&z_k^{(2)}&\cdots&z_k^{(q)}
  \end{pmatrix}.
\end{equation}
Here, $O_k\in\mathbb R^{pn\times r}$ is the observability matrix, which maps the realization state to the stacked measurements, and $Z_k\in\mathbb R^{r\times q}$ collects the states of the ensemble. To recover an $r$-dimensional realization exactly, we assume that $O_k$ has full column rank and $Z_k$ has full row rank at each time under consideration. Although the dimension conditions $pn\ge r$ and $q\ge r$ are necessary for this assumption, they are not sufficient on their own: the measurements must also resolve all realization directions, and the ensemble states must span them. Under these conditions, the ensemble states satisfy
\begin{equation}\label{eq:Zk evolution}
  Z_{k+1}=A_kZ_k,
\end{equation}
and the Moore--Penrose pseudoinverse then gives
\begin{equation}\label{eq:Ak_definition}
  A_k=Z_{k+1}Z_k^\dagger,
\end{equation}
where we used $Z_kZ_k^\dagger=I_r$.

In practice, however, the factors $O_k$ and $Z_k$ are not known. Following the realization based on singular value decomposition (SVD) in TVERA~\cite{majji2010TVERA}, we therefore estimate them from the leading $m$ singular components,
\begin{equation}
  H_k^{(p,q)}\approx U_{k,m}\Sigma_{k,m}V_{k,m}^{\mathsf T},
\end{equation}
and define
\begin{equation}\label{eq:hat OkZk definition}
  \hat O_k=U_{k,m}\Sigma_{k,m}^{1/2},
  \qquad
  \hat Z_k=\Sigma_{k,m}^{1/2}V_{k,m}^{\mathsf T}.
\end{equation}
Here, the retained singular values are positive, and $m$ is kept fixed across time. The transition matrix is then estimated as
\begin{equation}\label{eq:hat Ak definition}
  \hat A_k=\hat Z_{k+1}\hat Z_k^\dagger.
\end{equation}
When the data are noise-free and of rank $r$, choosing $m=r$ makes the SVD factorization exact. In the presence of noise, rank truncation, or a finite-dimensional approximation of nonlinear dynamics, on the other hand, the estimated factors do not necessarily satisfy an exact linear evolution. In this case, $\hat A_k$ is the minimizer of $\|\hat Z_{k+1}-B\hat Z_k\|_F$ over $B\in\mathbb R^{m\times m}$, and the corresponding transition residual is
\begin{equation}\label{eq:transition-residual}
  \hat Z_{k+1}-\hat A_k\hat Z_k
  =\hat Z_{k+1}\bigl(I_q-\hat Z_k^\dagger\hat Z_k\bigr).
\end{equation}
Note that this residual measures the mismatch between successive realization states, and thus it should be distinguished from the SVD truncation error of each Hankel-like matrix. The exact coordinate identities derived below hold under the assumed realization model with $m=r$.

\subsubsection{Coordinate transformations and spectral comparison}

The SVD defines a realization basis separately at each time, and the effect of this time-dependent choice of basis on the transition matrices is described by the time-varying coordinate transformations in TVERA~\cite{majji2010TVERA}. To see this directly in the exact-rank setting, we first note that the factorization $H_k^{(p,q)}=O_kZ_k$ implies $\operatorname{col}(H_k^{(p,q)})\subseteq\operatorname{col}(O_k)$. Since both spaces have dimension $r$, they coincide. Moreover, the exact SVD factorization gives the same column space for $\hat O_k$. As a result, the columns of $O_k$ and $\hat O_k$ form two bases of the same space, so that there exists an invertible matrix $T_k$ satisfying
\begin{equation}\label{eq:Ok-transform}
  \hat O_k=O_kT_k.
\end{equation}
Substituting this relation into $O_kZ_k=\hat O_k\hat Z_k$ and multiplying by $O_k^\dagger$, we then obtain
\begin{equation}\label{eq:Zk-transform}
  \hat Z_k=T_k^{-1}Z_k.
\end{equation}
Because $Z_k$ has full row rank, these two relations lead to
\begin{equation}\label{eq:Ak-transform}
  \begin{aligned}
    \hat A_k
    &=T_{k+1}^{-1}Z_{k+1}Z_k^\dagger T_k\\
    &=T_{k+1}^{-1}A_kT_k.
  \end{aligned}
\end{equation}
In other words, the estimated transition matrix maps between the basis at $t_k$ and the basis at $t_{k+1}$. Thus, whenever these two bases differ, \eqref{eq:Ak-transform} is not a similarity transformation, and the eigenvalues of $\hat A_k$ do not necessarily coincide with those of $A_k$.

TVERA resolves this issue by comparing the matrices after a coordinate correction~\cite{majji2010TVERA,gueho2021time}. With the notation above, the corrected matrices are given by
\begin{equation}\label{eq:tilde-transform}
  \tilde A_k=O_k^\dagger O_{k+1}A_k,
  \qquad
  \tilde{\hat A}_k=\hat O_k^\dagger\hat O_{k+1}\hat A_k.
\end{equation}
Since $O_k$ has full column rank, we have $(O_kT_k)^\dagger=T_k^{-1}O_k^\dagger$, and hence
\begin{equation}
  \begin{aligned}
    \tilde{\hat A}_k
    &=T_k^{-1}O_k^\dagger O_{k+1}T_{k+1}
    T_{k+1}^{-1}A_kT_k\\
    &=T_k^{-1}\tilde A_kT_k.
  \end{aligned}
\end{equation}
That is, the corrected matrices share the same eigenvalues in the exact-rank setting. We emphasize that this spectral equivalence holds between $\tilde A_k$ and $\tilde{\hat A}_k$, and it does not mean that their spectra coincide with that of the uncorrected matrix $A_k$. In KIND, we take the eigenvalues of the estimated corrected matrices as the diagonal entries of $\Lambda_k$, and match these entries across time to obtain the sequences on which the Koopman-matrix autoencoder is trained. Note that, in Materials and Methods of the main text, the estimated factors $\hat O_k$ and $\hat Z_k$ are denoted by $O_k$ and $X_k$, and the corrected estimate $\tilde{\hat A}_k$ is denoted by $\tilde A_k$.

The correction factor also admits a simple local interpretation. Suppose that $O(t)$ is a fixed continuous family of matrices with full column rank near $t$. Then, by continuity,
\begin{equation}
  O(t)^\dagger O(t+h)
  =I_r+O(t)^\dagger\bigl[O(t+h)-O(t)\bigr]
  \longrightarrow I_r
  \qquad (h\to0).
\end{equation}
If $O(t)$ is furthermore differentiable, the difference from the identity is $O(h)$. This explains why the alignment correction is small when the observability matrix varies smoothly over a short interval. We note, however, that applying this observation to Hankel matrices reconstructed at different sampling intervals additionally requires control of their dependence on $h$ and of their conditioning. In particular, this limit by itself does not establish the convergence of continuous-time generator spectra obtained by taking a logarithm and dividing by $h$.

The finite-data construction described so far is summarized in the following algorithm. While the coordinate identities above describe its exact-rank case, the algorithm itself is run with a chosen retained dimension $m$.

\begin{algorithm}[H]
  \caption{Estimating time-varying spectra from a trajectory ensemble}
  \label{alg:training-L-autoencoder}
  \begin{algorithmic}[1]
    \Require Measurements $\{\mathbf x_i^{(j)}\}_{i=1,\ldots,P;\,j=1,\ldots,Q}$, block count $p<P$, ensemble size $q\le Q$, retained dimension $m$
    \For{$k=1,\ldots,P-p+1$}
    \State Construct $H_k^{(p,q)}$ from the measurements using \eqref{eq:finite-hankel}.
    \State Compute its leading $m$ singular components $U_{k,m},\Sigma_{k,m},V_{k,m}$.
    \State $\hat O_k\gets U_{k,m}\Sigma_{k,m}^{1/2}$, $\hat Z_k\gets\Sigma_{k,m}^{1/2}V_{k,m}^{\mathsf T}$.
    \EndFor
    \For{$k=1,\ldots,P-p$}
    \State $\hat A_k\gets\hat Z_{k+1}\hat Z_k^\dagger$.
    \State $\tilde{\hat A}_k\gets\hat O_k^\dagger\hat O_{k+1}\hat A_k$.
    \State Form $\Lambda_k$ from the eigenvalues of $\tilde{\hat A}_k$.
    \EndFor
    \State Match eigenvalue entries across adjacent times as described in the implementation section.
    \State \Return $\{\Lambda_k\}_{k=1}^{P-p}$.
  \end{algorithmic}
\end{algorithm}

\subsection{KIND: Koopman identification of non-autonomous dynamics}

Although KIND learns from measurements taken at discrete times, it reconstructs trajectories between them. The following two propositions quantify how small errors at the measurement times translate into accurate reconstruction throughout the sampled interval, provided that the second time derivative of the reconstruction error is bounded. The first proposition deals with the reconstructed Koopman matrices, and the second with the decoded state trajectories. Both proofs rely on the remainder estimate of linear interpolation applied to the error curve, so that each bound consists of a contribution from the sampled errors and an additional term proportional to the squared sampling interval. Here, the sampled errors refer to maximum residual norms, and we discuss their relation to the training losses below.

Throughout both results, we consider uniformly spaced times $t_k=kh$ for $k=0,\ldots,N$, with $h=\Delta t$ and $T=Nh$, and relabel the available Koopman matrices accordingly. In what follows, matrix norms are Frobenius norms, and state-vector norms are Euclidean norms.

\subsubsection{Reconstructing Koopman matrices between measurements}

Recall that the encoder $u$ maps each Koopman matrix to a latent variable $L_k$, the trainable matrix $M$ advances this variable by one sampling step, and the decoder $v$ maps it back to a Koopman matrix. As in the training of Koopman autoencoders~\cite{lusch2018deep}, the reconstruction $v(u(\Lambda_k))$ and the prediction $v(Mu(\Lambda_k))$ are compared with $\Lambda_k$ and $\Lambda_{k+1}$, respectively, and the resulting differences define the reconstruction residual and the one-step prediction residual used in Materials and Methods. For an intermediate time $t=t_k+\tau h$, KIND decodes the fractional latent evolution $M^\tau u(\Lambda_k)$. Hence, the two sampled residuals control this local reconstruction at its endpoints.

The fractional powers of $M$ are defined through the latent parameterization. Specifically, for a complex latent multiplier $m_j=\exp(a_j+\mathrm i b_j)$, the fixed phase parameter $b_j$ gives $m_j^\tau=\exp(\tau a_j+\mathrm i\tau b_j)$. Equivalently, each real two-dimensional scale-rotation block is evaluated with log-scale $\tau a_j$ and angle $\tau b_j$. To define the error between measurements, we also need a reference against which the reconstruction is compared. For this purpose, we fix a twice continuously differentiable diagonal reference curve $\Lambda_{\mathrm d}(t)$ with $\Lambda_{\mathrm d}(t_k)=\Lambda_k$, independently of the learned reconstruction. While its values at the measurement times are specified by the sampled matrices, its behavior between them is an assumption of our analysis. The subscript is used to distinguish these discrete-time multipliers from the continuous-time rates that evolve the Koopman coordinates.

\begin{proposition}[Koopman-matrix reconstruction]\label{prop:koopman-reconstruction}
  For each interval $[t_k,t_{k+1}]$, define the local reconstruction and its error by
  \begin{equation}\label{eq:Lambda-local-reconstruction}
    \widetilde\Lambda_k(t)=v\!\left(M^{(t-t_k)/h}u(\Lambda_k)\right),
    \qquad
    e_k(t)=\widetilde\Lambda_k(t)-\Lambda_{\mathrm d}(t).
  \end{equation}
  Suppose that the fractional powers use a fixed smooth parameterization, that each $e_k$ is twice continuously differentiable on its closed interval, and that
  \begin{equation}\label{eq:e-bound}
    \max_{0\le k<N}\ \sup_{t\in[t_k,t_{k+1}]}\|e_k''(t)\|\le C_\Lambda.
  \end{equation}
  Assume that the sampled reconstruction and one-step prediction errors satisfy
  \begin{equation}
    \begin{aligned}
      \max_{0\le k\le N}\|v(u(\Lambda_k))-\Lambda_k\|&\le\varepsilon_{\mathrm{rec}},\\
      \max_{0\le k<N}\|v(Mu(\Lambda_k))-\Lambda_{k+1}\|&\le\varepsilon_{\mathrm{pred}}.
    \end{aligned}
  \end{equation}
  Then, for $t=t_k+\tau h$ with $0\le\tau\le1$,
  \begin{equation}\label{eq:Lambda-sharp-bound}
    \|\widetilde\Lambda_k(t)-\Lambda_{\mathrm d}(t)\|
    \le(1-\tau)\varepsilon_{\mathrm{rec}}
    +\tau\varepsilon_{\mathrm{pred}}
    +\frac{C_\Lambda}{2}\tau(1-\tau)h^2.
  \end{equation}
  Consequently, the uniform error over all local reconstructions satisfies
  \begin{equation}\label{eq:Lambda-uniform-bound}
    \max_{0\le k<N}\ \sup_{t\in[t_k,t_{k+1}]}
    \|\widetilde\Lambda_k(t)-\Lambda_{\mathrm d}(t)\|
    \le\max\{\varepsilon_{\mathrm{rec}},\varepsilon_{\mathrm{pred}}\}
    +\frac{C_\Lambda}{8}h^2.
  \end{equation}
\end{proposition}

\noindent\textit{Proof.}
On a fixed interval, we rescale the error and subtract the line joining its endpoint values:
\begin{equation}\label{eq:ER-transform}
  E(\tau)=e_k(t_k+\tau h),
  \qquad
  R(\tau)=E(\tau)-(1-\tau)E(0)-\tau E(1).
\end{equation}
Then the remainder satisfies $R(0)=R(1)=0$ and $R''(\tau)=h^2e_k''(t_k+\tau h)$. Integrating twice and imposing these endpoint values, we obtain
\begin{equation}
  R(\tau)=-(1-\tau)\int_0^\tau sR''(s)\,ds
  -\tau\int_\tau^1(1-s)R''(s)\,ds.
\end{equation}
Together with the curvature bound \eqref{eq:e-bound}, this implies
\begin{equation}\label{eq:R-sharp-bound}
  \begin{aligned}
    \|R(\tau)\|
    &\le C_\Lambda h^2\left[(1-\tau)\int_0^\tau s\,ds
    +\tau\int_\tau^1(1-s)\,ds\right]\\
    &=\frac{C_\Lambda}{2}\tau(1-\tau)h^2.
  \end{aligned}
\end{equation}
On the other hand, the local definition gives $E(0)=v(u(\Lambda_k))-\Lambda_k$ and $E(1)=v(Mu(\Lambda_k))-\Lambda_{k+1}$. Hence, applying the triangle inequality to \eqref{eq:ER-transform} proves \eqref{eq:Lambda-sharp-bound}. Finally, \eqref{eq:Lambda-uniform-bound} follows from the inequalities $\tau(1-\tau)\le1/4$ and $(1-\tau)\varepsilon_{\mathrm{rec}}+\tau\varepsilon_{\mathrm{pred}}\le\max\{\varepsilon_{\mathrm{rec}},\varepsilon_{\mathrm{pred}}\}$.\hfill$\blacksquare$

\noindent\textbf{Remark 1 (Consistency at interval boundaries).}
At a measurement time shared by two adjacent intervals, the prediction from the preceding interval and the reconstruction from the following interval may differ, but by at most $\varepsilon_{\mathrm{pred}}+\varepsilon_{\mathrm{rec}}$. Both values satisfy the uniform bound, and any such jump vanishes as these endpoint errors vanish. Smoothness is required only within each local interval, so the adjacent reconstructions do not have to agree exactly where they join.

Proposition~\ref{prop:koopman-reconstruction} concerns the discrete-time multipliers relative to the prescribed reference. In the state reconstruction, the local decoded multipliers define $\widetilde\Lambda(t)$, which is then converted to rates as $\Lambda(t)=h^{-1}\log\widetilde\Lambda(t)$. Transferring the bound to these rates therefore requires, in addition, control of the logarithm on a consistent branch away from zero and of the error amplification by $h^{-1}$. Moreover, the accuracy of the TVERA estimates of the sampled targets has to be analyzed separately.

\subsubsection{Reconstructing state trajectories between measurements}

Once the Koopman dynamics are learned, KIND maps an initial state to $\bm\xi(0)=\psi(\mathbf x(0))$, evolves the Koopman coordinates according to $\dot{\bm\xi}(t)=\Lambda(t)\bm\xi(t)$, and decodes the trajectory as $\hat{\mathbf x}(t)=\phi(\bm\xi(t),t)$. During training, this decoded trajectory is compared with the measurements at the sampled times. The next proposition applies directly to the total error of the decoded state trajectory, in which the effects of the learned embedding, evolution, and decoder are all included. As a result, it relates the state-estimation residuals to the error between measurements without requiring a separate error bound for each learned component.

\begin{proposition}[State-trajectory reconstruction]\label{prop:state-reconstruction}
  Let $\hat{\mathbf x}(t)=\phi(\bm\xi(t),t)$ be a continuous reconstruction on $[0,T]$, and define $e(t)=\hat{\mathbf x}(t)-\mathbf x(t)$. Suppose that the restriction of $e$ to each $[t_k,t_{k+1}]$ is twice continuously differentiable, with one-sided derivatives at the endpoints, and that
  \begin{equation}
    \max_{0\le k<N}\ \sup_{t\in[t_k,t_{k+1}]}\|e''(t)\|\le C_x,
    \qquad
    \max_{0\le k\le N}\|e(t_k)\|\le\varepsilon_{\mathrm{est}}.
  \end{equation}
  Then, for $t=t_k+\tau h$ with $0\le\tau\le1$,
  \begin{equation}\label{eq:x-sharp-bound}
    \|\hat{\mathbf x}(t)-\mathbf x(t)\|
    \le(1-\tau)\|e(t_k)\|+\tau\|e(t_{k+1})\|
    +\frac{C_x}{2}\tau(1-\tau)h^2.
  \end{equation}
  Consequently,
  \begin{equation}\label{eq:x-uniform-bound}
    \sup_{t\in[0,T]}\|\hat{\mathbf x}(t)-\mathbf x(t)\|
    \le\varepsilon_{\mathrm{est}}+\frac{C_x}{8}h^2.
  \end{equation}
\end{proposition}

\noindent\textit{Proof.}
On each interval, we set $E(\tau)=e(t_k+\tau h)$ and subtract its endpoint interpolant as in \eqref{eq:ER-transform}. By the same integral identity used in the proof of Proposition~\ref{prop:koopman-reconstruction}, the remainder is bounded by $C_x\tau(1-\tau)h^2/2$, and adding the endpoint terms proves \eqref{eq:x-sharp-bound}. Taking the supremum and using the sampled error bound then gives \eqref{eq:x-uniform-bound}.\hfill$\blacksquare$

\noindent\textbf{Remark 2 (Sampling density and convergence).}
Each of the two bounds separates the sampled endpoint errors from the additional error allowed between measurements. To see what this implies for convergence, let us consider reconstructions indexed by $h$ on a fixed interval $[0,T]$ as $h\to0$. Since the discrete-time targets and their prescribed reference may also depend on $h$, the multiplier errors are measured relative to the corresponding reference $\Lambda_{\mathrm d,h}$. If
\begin{equation}
  \varepsilon_{\mathrm{rec}}(h)\to0,\qquad
  \varepsilon_{\mathrm{pred}}(h)\to0,\qquad
  \varepsilon_{\mathrm{est}}(h)\to0,
\end{equation}
and
\begin{equation}
  C_\Lambda(h)h^2\to0,
  \qquad C_x(h)h^2\to0,
\end{equation}
then the corresponding uniform multiplier and state-trajectory reconstruction errors tend to zero throughout the sampled interval. In particular, uniformly bounded curvature constants are sufficient for the curvature contributions to vanish, and under these uniform bounds, sampled errors of order $O(h^2)$ lead to uniform reconstruction errors of order $O(h^2)$. At a fixed sampling interval, on the other hand, the additional term $C_\Lambda h^2/8$ or $C_xh^2/8$ remains in the bound even when the sampled errors are zero. For nonuniform sampling, the local bounds hold with the corresponding interval lengths, and the uniform bound with the largest gap between measurements.

\noindent\textbf{Remark 3 (Relation to training losses).}
The reconstruction, prediction, and state-estimation losses penalize the sampled residuals that appear in the propositions. Some care is needed, however, when the bounds are applied in practice. First, the evaluated residuals must include the endpoints of the reconstruction under consideration. For instance, in windowed training, a multistep prediction from an earlier window start is generally different from the one-step prediction initialized at the current measurement. In addition, the losses are averages, whereas the propositions involve maxima. For $K$ endpoint residuals with mean squared norm $\ell$, their maximum norm is bounded by $\sqrt{K\ell}$, and if the reported loss additionally averages over $D$ real scalar components per residual, the corresponding bound becomes $\sqrt{KD\ell}$. Thus, when the number of residuals changes under refinement, it is sufficient that the relevant product $K\ell$ (or $KD\ell$) converges to zero for these loss-based bounds to imply vanishing maximum errors.

We also remark that the curvature bounds remain additional assumptions, as they are not controlled by these discrete losses alone. When multiple trajectories are considered, endpoint and curvature bounds common to all of them give a result that is uniform over the ensemble. Extrapolation and generalization to new initial conditions, however, need to be assessed separately. In summary, within the sampled interval, the two propositions quantify how small sampled residuals, together with a controlled error curvature, support accurate reconstruction between measurements.

\section{Supplementary information for implementation}\label{sec:implementation}

We implemented KIND in three successive stages: spectral estimation from the sampled trajectories, learning the evolution of the estimated Koopman matrices, and learning the initial-state encoder and the state decoder. The spectral stage was completed before the Koopman-matrix autoencoder was trained, and the parameters of this autoencoder were then held fixed during state-space training. In this section, we describe the data construction, numerical representations, training objectives, and trajectory reconstruction used in these stages.

\subsection{TVERA implementation for the numerical experiments}\label{sec:implementation-tvera}

To apply Algorithm~\ref{alg:training-L-autoencoder} to each numerical system, we specified the number of time blocks in the Hankel-like matrix and the retained rank. We then matched the estimated eigenvalues across successive time points to form the sequences used to train the Koopman-matrix autoencoder.

\subsubsection{Trajectory layout and rank truncation}

In the numerical experiments, the input consisted of $q$ trajectories with $P$ sampled times and $n$ observed state variables. All trajectories shared the same time grid and governing dynamics, but started from different initial conditions. Each column of the Hankel-like matrix in \eqref{eq:finite-hankel} stacked $p$ successive state vectors, resulting in a matrix of size $pn\times q$. We used all available training trajectories as columns, and constructed the matrix directly from the raw state variables.

At every time, we retained the largest $m$ singular components in the SVD, keeping the retained dimension the same throughout a sequence. We also verified that $m$ did not exceed the numerical rank of either of the two Hankel-like matrices used to estimate a transition. Table~\ref{tab:hankel-settings} lists the values of $p$ and $m$ chosen for the three numerical systems. Here, the block count $p$ determines the temporal extent of each column, whereas $m$ determines the dimension of the estimated Koopman matrices. Given $P$ measurements, this construction yields $P-p+1$ Hankel-like matrices and $P-p$ evolution matrices. Estimating the evolution matrix at $t_k$ requires measurements through $t_{k+p}$, since the calculation involves both $H_k^{(p,q)}$ and $H_{k+1}^{(p,q)}$.

\begin{table}[H]
  \centering
  \caption{\textbf{Hankel construction for the numerical comparisons.} Here, $n$ is the observed state dimension, $q$ is the number of trajectory columns, $p$ is the number of time blocks, and $m$ is the retained rank. The trajectory counts listed are the baseline values, which were varied in the training-trajectory-count experiments.}
  \label{tab:hankel-settings}
  \begin{tabular}{lrrrr}
    \toprule
    System & $n$ & $q$ & $p$ & $m$\\
    \midrule
    Illustrative example & 2 & 36 & 7 & 3\\
    Duffing oscillator & 2 & 1,000 & 30 & 7\\
    Non-autonomous Lorenz system & 3 & 100 & 30 & 7\\
    \bottomrule
  \end{tabular}
\end{table}

\subsubsection{Matching eigenvalues across time}

We computed the SVD, pseudoinverses, and eigenvalues of the corrected matrices $\tilde{\hat A}_k$ defined in \eqref{eq:tilde-transform} using NumPy~\cite{harris2020numpy}. Since an eigendecomposition does not return the eigenvalues in an order that is consistent across time, we matched them before training the Koopman-matrix autoencoder. Let $\lambda_k^{(i)}$ denote the $i$th tracked eigenvalue at time $t_k$, and let $\eta_{k+1}^{(j)}$ denote an unmatched candidate at the next time. We defined the matching costs as
\begin{equation}
  \begin{aligned}
    C_{\mathrm{val}}^{(i,j,k)}
    &=\left|\eta_{k+1}^{(j)}-\lambda_k^{(i)}\right|,\\
    C_{\mathrm{inc}}^{(i,j,k)}
    &=\left|(\eta_{k+1}^{(j)}-\lambda_k^{(i)})
    -(\lambda_k^{(i)}-\lambda_{k-1}^{(i)})\right|.
  \end{aligned}
\end{equation}
The second cost compares successive increments at the fixed sampling interval. Since no preceding increment is available at the first matching step, only the value cost was used there. For all subsequent steps, we used the gated cost
\begin{equation}\label{eq:total-cost}
  C_{\mathrm{Total}}^{(i,j,k)}
  =
  \begin{cases}
    \omega_{\mathrm{val}}C_{\mathrm{val}}^{(i,j,k)}
    +\omega_{\mathrm{inc}}C_{\mathrm{inc}}^{(i,j,k)},
    & C_{\mathrm{val}}^{(i,j,k)}\le\tau_{\mathrm{match}},\\
    \omega_{\mathrm{val}}C_{\mathrm{val}}^{(i,j,k)}+P_{\mathrm{match}},
    & C_{\mathrm{val}}^{(i,j,k)}>\tau_{\mathrm{match}}.
  \end{cases}
\end{equation}
We set $\omega_{\mathrm{val}}=\omega_{\mathrm{inc}}=1$, $\tau_{\mathrm{match}}=10^{-3}$, and $P_{\mathrm{match}}=10^{6}$. Thus, a candidate outside the threshold was still admissible, but incurred the additional penalty.

We computed the assignment greedily, following the order of the previously tracked components. Specifically, each component was paired with the lowest-cost candidate that had not already been assigned at that step. This yields a one-to-one correspondence without having to solve the global minimum-cost assignment problem. The resulting sequence defines the diagonal entries of $\Lambda_k$. This matching is intended to promote the temporal consistency of the estimated components. It neither resolves ambiguities at repeated eigenvalues nor establishes a unique Koopman coordinate system.

\subsection{Koopman-matrix autoencoder}\label{sec:lambda-implementation}

TVERA provides the Koopman matrices only at the discrete measurement times. In the second stage, the Koopman-matrix autoencoder learns their temporal evolution in a latent space governed by a constant matrix, which allows the matrices to be reconstructed between measurements as well. Below, we describe the numerical representation, training objective, and network settings used in this stage.

\subsubsection{Complex representation and latent evolution}

Both the encoder and the decoder of the Koopman-matrix autoencoder were fully connected networks with sigmoid-weighted linear unit (SiLU) hidden activations~\cite{elfwing2018SiLU} and affine output layers. Since the diagonal of $\Lambda_k$ is complex, we represented it at the encoder input and the decoder output by the real vector
\begin{equation}
  \mathbf r_k=
  \bigl(\operatorname{Re}\lambda_k^{(1)},\ldots,\operatorname{Re}\lambda_k^{(m)},
  \operatorname{Im}\lambda_k^{(1)},\ldots,\operatorname{Im}\lambda_k^{(m)}\bigr)^\top
  \in\mathbb R^{2m}.
\end{equation}
Similarly, the encoder output had $2l$ real components, which were grouped into adjacent pairs to represent $l$ complex latent coordinates. Each pair evolved through a trainable scale-rotation block,
\begin{equation}\label{eq:real-latent-matrix}
  M_{\mathbb R}=\operatorname{blockdiag}_{j=1}^{l}
  \left[
    e^{a_j}
    \begin{pmatrix}
      \cos b_j&-\sin b_j\\
      \sin b_j&\cos b_j
    \end{pmatrix}
  \right].
\end{equation}
This is the real representation of $M=\operatorname{diag}(e^{a_j+\mathrm i b_j})$. For a fractional step $s$, we replaced $a_j$ and $b_j$ with $sa_j$ and $sb_j$, so that the learned phase $b_j$ specifies the branch used for the fractional evolution. We left the log-scales unconstrained, which allows both growth and decay.

Before training, we replaced every TVERA eigenvalue with modulus below $\epsilon_\lambda=0.1$ by the positive real value $\epsilon_\lambda$, thereby setting its phase to zero. We applied neither input normalization nor upper-magnitude clipping. In the training objective below, $\mathbf r_k$ denotes the real vector obtained after this preprocessing, which serves both as the encoder input and as the reconstruction or prediction target.

Finally, the decoded eigenvalues were recovered by combining the first $m$ outputs as real parts with the last $m$ outputs as imaginary parts.

\subsubsection{Windowed training objective}

We trained the autoencoder on all overlapping windows of $W_\Lambda$ consecutive Koopman matrices, with a stride of one measurement. For a window beginning at index $k$, the latent prediction and the decoded prediction at offset $s$ were
\begin{equation}
  \mathbf z_{k,s}=M_{\mathbb R}^{s}u(\mathbf r_k),
  \qquad
  \widehat{\mathbf r}_{k,s}=v(\mathbf z_{k,s}).
\end{equation}
Since $W_\Lambda$ counts observations, the longest prediction spans $W_\Lambda-1$ sampling steps, which corresponds to the rollout length in Materials and Methods of the main text. For a minibatch $\mathcal{B}$ of $B$ windows and $W_\Lambda \ge 2$, we minimized the objective
\begin{equation}\label{eq:lambda-window-loss}
  \begin{aligned}
    \mathcal J_\Lambda
    ={}&\frac{1}{2mBW_\Lambda}
    \sum_{k\in\mathcal B}\sum_{s=0}^{W_\Lambda-1}
    \|\widehat{\mathbf r}_{k,s}-\mathbf r_{k+s}\|_2^2\\
    &+\frac{\omega_{\mathrm{lin}}}{2lB(W_\Lambda-1)}
    \sum_{k\in\mathcal B}\sum_{s=1}^{W_\Lambda-1}
    \|\mathbf z_{k,s}-u(\mathbf r_{k+s})\|_2^2.
  \end{aligned}
\end{equation}
The first term combines the reconstruction at $s=0$ with the predictions at subsequent times. The second term encourages the evolved latent coordinates to be consistent with the directly encoded ones, as in the training of Koopman autoencoders~\cite{lusch2018deep}, and gradients were propagated through both encoder evaluations in this term. With the averaging factors above, these losses are means over real scalar components.

The training windows were shuffled at each epoch. Given $N_\Lambda$ windows and a target of $b_\Lambda$ minibatches, we set the minibatch size to $\max\{1,\lceil N_\Lambda/\max(1,b_\Lambda)\rceil\}$. For optimization, we used Adam with decoupled weight decay (AdamW)~\cite{loshchilov2018decoupled}, with separate parameter groups for the latent scale-rotation parameters and for the encoder and decoder networks (see Table~\ref{tab:lambda-settings} for the learning rates and weight decay). We applied weight decay to both groups and clipped the total gradient norm at 1. The learning rates were reduced by a StepLR scheduler at the intervals and by the factors listed in the same table.

\subsubsection{Network architectures and training settings}

The settings used to train the Koopman-matrix autoencoder for the three numerical systems are summarized in Table~\ref{tab:lambda-settings}, and the corresponding settings for state-space training are given in Table~\ref{tab:KIND-hyperparameters}.

\begin{table}[H]
  \centering
  \small
  \caption{\textbf{Koopman-matrix training settings for the numerical comparisons.} The hidden widths apply to both the encoder and the decoder. Separate learning rates were specified for the latent evolution matrix $M$ and for the encoder and decoder networks.}
  \label{tab:lambda-settings}
  \begin{tabular}{lccc}
    \toprule
    Setting & Illustrative & Duffing & Lorenz\\
    \midrule
    Hidden widths & $256,256,256$ & $256,256,256$ & $256,256,256$\\
    Complex latent dimension $l$ & 12 & 15 & 21\\
    Window length $W_\Lambda$ & 7 & 7 & 7\\
    Consistency weight $\omega_{\mathrm{lin}}$ & 10 & 0.1 & 1\\
    Maximum epochs & 20,000 & 20,000 & 10,000\\
    Base learning rate & $10^{-3}$ & $10^{-3}$ & $10^{-3}$\\
    Learning rate for $M$ & $10^{-1}$ & $10^{-1}$ & $10^{-1}$\\
    Learning rate for networks & $10^{-3}$ & $10^{-3}$ & $10^{-3}$\\
    Weight decay & $10^{-5}$ & $10^{-5}$ & $10^{-5}$\\
    Target batch count $b_\Lambda$ & 3 & 3 & 5\\
    StepLR interval (epochs) & 2,000 & 2,000 & 100\\
    StepLR decay factor & 0.9 & 0.9 & 0.95\\
    \bottomrule
  \end{tabular}
\end{table}
We trained all Koopman-matrix autoencoders for the prescribed maximum number of epochs, without early stopping.

\subsection{State-space autoencoder}\label{sec:state-implementation}

In the final stage, the state-space autoencoder uses the learned Koopman dynamics to reconstruct trajectories from an initial state. Below, we describe how the estimated Koopman multipliers are converted to continuous-time rates, how the Koopman coordinates are propagated, and how the encoder and decoder are trained.

\subsubsection{Continuous-time rates and a shared propagator}

Once the Koopman-matrix autoencoder was trained, we fixed its parameters. The discrete-time multipliers were then obtained from the local reconstruction in \eqref{eq:Lambda-local-reconstruction} at all times required for state propagation, including the intermediate Runge--Kutta stages. Each local reconstruction was initialized from the encoded, preprocessed TVERA estimate at the left endpoint of its interval. Note that decoding this initial encoding does not necessarily recover the target exactly, and that adjacent local reconstructions do not necessarily agree at their shared endpoint. We converted the decoded diagonal entries $\widetilde\lambda^{(j)}(t)$ to continuous-time rates by
\begin{equation}\label{eq:implementation-rates}
  \Lambda_{jj}(t)=
  \frac{\log|\widetilde\lambda^{(j)}(t)|
  +\mathrm i\,\operatorname{unwrap}\!\left(\arg\widetilde\lambda^{(j)}(t)\right)}
  {\Delta t_{\mathrm{data}}}.
\end{equation}
Here, phase unwrapping was applied componentwise, and separately along the endpoint and midpoint time grids. This conversion is based on the observation interval rather than on the finer integration step, and it requires the decoded multipliers to be nonzero.

Depending on the system (Table~\ref{tab:KIND-hyperparameters}), we additionally subtracted from each complex rate its temporal mean over the dense training grid. We denote the rates used for propagation by $\alpha_j(t)$, which equal $\Lambda_{jj}(t)$ without centering and $\Lambda_{jj}(t)-\overline{\Lambda}_{jj}$ with centering. The same mean was used during evaluation. This operation centers the rates, not the observed state variables.

Since the propagation matrix is diagonal, the response to any encoded initial state can be written in terms of a common diagonal propagator,
\begin{equation}\label{eq:shared-propagator}
  g_j(t)=\exp\!\left(\int_0^t\alpha_j(s)\,ds\right),
  \qquad
  G(t)=\operatorname{diag}(g_1(t),\ldots,g_m(t)),
  \qquad
  \bm\xi_i(t)=G(t)\psi(\mathbf x_i(0)).
\end{equation}
We evaluated these gains numerically by integrating $\dot g_j = \alpha_j(t)\,g_j$ from $g_j(0)=1$ with the fourth-order Runge--Kutta (RK4) method, so that an analytic evaluation of the integral is not required. The gains were computed only once and then reused across trajectories and optimization steps during state-space training, which avoids repeating the integration whenever the initial-state encoder and decoder are updated. For dense evaluation, one can equivalently integrate the encoded initial state directly.

\subsubsection{State reconstruction and training windows}

The initial-state encoder mapped $\mathbf x_i(0)\in\mathbb R^n$ to $2m$ real outputs, ordered as all real parts followed by all imaginary parts. The decoder took these $2m$ components of $\bm\xi_i(t)$ together with the scalar time $t$ as inputs, and returned $\widehat{\mathbf x}_i(t)\in\mathbb R^n$. Both networks used SiLU hidden activations and affine output layers, and time was measured from the start of the original trajectory.

For state-space training, we used windows containing at most $W_x$ measurement times, which were allowed to overlap. It is worth noting that a window beginning later in the trajectory was not initialized from the observed state at the window start. Instead, it still used the encoding of $\mathbf x_i(0)$ and the propagator from time zero. For a minibatch $\mathcal B_x$ containing $B_x$ windows of the same length $w$, the loss was
\begin{equation}\label{eq:state-window-loss}
  \mathcal J_x=
  \frac{1}{nB_xw}
  \sum_{(i,k)\in\mathcal B_x}\sum_{s=0}^{w-1}
  \left\|
  \phi\!\left(G(t_{k+s})\psi(\mathbf x_i(0)),t_{k+s}\right)
  -\mathbf x_i(t_{k+s})
  \right\|_2^2.
\end{equation}
This corresponds to a mean squared error (MSE) over trajectory windows, times, and state components.

The window starts were taken from the measurement indices, and when the target number of starts was smaller than the number of measurements, we selected them on an evenly spaced integer grid. Windows that reached the trajectory endpoint were retained with their available lengths and grouped by length. We shuffled both the order of the windows within each group and the order of the groups. The minibatch size was determined from the total number of trajectory windows and the target batch count by the same ceiling rule as above. As in Koopman-matrix training, we used AdamW and StepLR for optimization, but gradient norms were not clipped in state-space training.

\begin{table}[H]
  \centering
  \small
  \caption{\textbf{State-space training settings for the numerical comparisons.}}
  \label{tab:KIND-hyperparameters}
  \begin{tabular}{lccc}
    \toprule
    Setting & Illustrative & Duffing & Lorenz\\
    \midrule
    Encoder hidden widths & $32,32$ & $128,128$ & $64,128,64$\\
    Decoder hidden widths & $64,128,64$ & $256,512,256$ & $256,512,256$\\
    Maximum epochs & 40,000 & 20,000 & 20,000\\
    Learning rate & $10^{-3}$ & $10^{-3}$ & $10^{-3}$\\
    Weight decay & 0.007 & 0.007 & 0.1\\
    Window length $W_x$ & 10 & 10 & 7\\
    Target window starts & 100 & 100 & 100\\
    Target batch count & 30 & 5 & 2\\
    StepLR interval (epochs) & 2,000 & 800 & 1,000\\
    StepLR decay factor & 0.9 & 0.9 & 0.9\\
    Logging interval (epochs) & 500 & 500 & 500\\
    Stopping patience (evaluations) & off & 7 & 8\\
    Rate centering & off & on & on\\
    Exponential moving average decay & 0.999 & 0.999 & 0.999\\
    \bottomrule
  \end{tabular}
\end{table}

\subsection{Stopping criteria and checkpoint selection}\label{sec:stopping}

During state-space training, we monitored the mean minibatch training loss at the logging intervals listed in Table~\ref{tab:KIND-hyperparameters}. Whenever the logged loss fell below the lowest previously logged value, the patience counter was reset, whereas a higher loss increased the counter by one and an equal loss left it unchanged. Training was terminated at the maximum epoch count or, when early stopping was enabled, as soon as the counter reached the stopping patience listed in the same table.

For the Koopman-matrix autoencoder, we used the parameters obtained at the end of training. For the state-space autoencoder, on the other hand, we maintained exponential moving averages of the encoder and decoder parameters, which were updated after each optimizer step with a decay factor of 0.999, and we used these averaged parameters for evaluation. During training, we saved a checkpoint whenever the dense-grid MSE on the trajectory used for visualization improved, and we used the best checkpoint for the reported results.

\subsection{Numerical data and evaluation}\label{sec:numerical-implementation}

We generated the reference trajectories using fourth-order Runge--Kutta integration with a time step of $10^{-4}$, with initial conditions sampled uniformly from the domains in Table~\ref{tab:numerical-data}. For the baseline comparisons, observations were sampled at intervals of $0.1$, and this interval was varied in the sampling-interval experiments. The simulations were extended beyond the final Koopman-matrix estimation time in order to supply the additional observations required by the Hankel construction.

\begin{table}[H]
  \centering
  \small
  \caption{\textbf{Initial conditions for the numerical examples.} The ensemble sizes and Hankel parameters are given in Table~\ref{tab:hankel-settings}.}
  \label{tab:numerical-data}
  \begin{tabular}{lc}
    \toprule
    System & Training domain\\
    \midrule
    Illustrative example & $[0,1]^2$\\
    Duffing oscillator & $[-1.5,1.5]^2$\\
    Non-autonomous Lorenz system &
    $[-2.5,2.5]^2\times[12.5,17.5]$\\
    \bottomrule
  \end{tabular}
\end{table}

\subsubsection{Periodic replay}

For trajectory continuation, KIND repeatedly used a reconstructed sequence of continuous-time Koopman rates over an interval of length $T_{\mathrm{mod}}$. Specifically, at each repetition boundary, the final predicted state was re-encoded into Koopman coordinates, which were then evolved using the same rate sequence. The state decoder was given the time measured from the start of each repetition interval, and no additional observations were supplied during this continuation.

We used $T_{\mathrm{mod}}=3$ for the illustrative example, continuing from $t=3$ to $t=10$, and $T_{\mathrm{mod}}=4$ for the Duffing oscillator, continuing from $t=4$ to $t=20$. These prescribed repetition intervals are integer multiples of the periods of the time-varying parameters.

\subsection{Baseline methods and comparison}\label{sec:baseline-implementation}

To assess the estimation accuracy and computational cost of KIND, we compared it with two baseline methods: neural ordinary differential equations (neural ODE)~\cite{Chen2018NeuralODE} and time-varying sparse identification of nonlinear dynamics (TVSINDy)~\cite{li2019discovering}. In this section, we describe how these two baselines were implemented and how their performance was evaluated.

\subsubsection{Neural ODE}

The neural ODE baseline~\cite{Chen2018NeuralODE} represents the state dynamics as $\dot{\mathbf x}=f_\theta(\mathbf x,t)$, where $f_\theta$ is a fully connected network that receives the state and the scalar time as inputs. We used a network with three hidden layers with SiLU activations and an affine output layer (see Table~\ref{tab:neuralODE-hyperparameters} for the system-specific architecture and training settings).

We trained the network on full-trajectory rollouts, each initialized from the first observed state of the trajectory. The loss was the mean squared prediction error over the minibatch, all measurement times including the initial time, and all state components. The trajectories were assigned to fixed minibatches of approximately equal size, without shuffling. For optimization, we used Adam~\cite{kingma2014adam} with an initial learning rate of $10^{-3}$, zero weight decay, and no gradient clipping, and the learning rate was multiplied by 0.9 every 1,000 epochs using StepLR.

Both the forward integration and the adjoint solver were based on RK4 in \texttt{torchdyn}~\cite{poli2021torchdyn}. During training, the measurement grid was used directly for the illustrative example, whereas each measurement interval was subdivided into steps no larger than $10^{-2}$ for the Duffing and Lorenz runs. Dense evaluation was performed on the $10^{-4}$ reference grid. We used this fixed-step solver throughout and did not use adaptive error tolerances.

For early stopping, we monitored the component-averaged training error accumulated during each logged epoch. We checked this criterion at epoch 1, at each logging interval, and at the final epoch, and terminated training after five consecutive checks without a strict improvement (i.e., a tie was counted as a non-improvement), subject to the maximum epoch count. We retained both the checkpoint with the lowest logged training error and the final checkpoint, and evaluated them separately. In the comparison, we used the errors of the former on the additional initial conditions.

\begin{table}[H]
  \centering
  \small
  \caption{\textbf{Neural ODE training settings for the numerical comparisons.} Measurements were sampled at intervals of $0.1$. The integration steps used during training are listed separately.}
  \label{tab:neuralODE-hyperparameters}
  \begin{tabular}{lccc}
    \toprule
    Setting & Illustrative & Duffing & Lorenz\\
    \midrule
    Hidden widths & $128,256,128$ & $256,512,256$ & $256,512,256$\\
    Training trajectories & 36 & 1,000 & 100\\
    Minibatches per epoch & 5 & 4 & 4\\
    Training integration step & $0.1$ & $\le10^{-2}$ & $\le10^{-2}$\\
    Maximum epochs & 10,000 & 3,000 & 3,000\\
    Logging interval (epochs) & 100 & 50 & 50\\
    Additional evaluation trajectories & 8 & 200 & 20\\
    \bottomrule
  \end{tabular}
\end{table}

For periodic replay, the model was first integrated with the original time as its input. After a prescribed switching time, the integration proceeded in segments, using time modulo the repetition interval. Each segment started from the preceding predicted endpoint, without further observations. For the illustrative example, we switched at $t=3$ and continued the integration to $t=10$ with period 3, whereas for the Duffing oscillator, we switched at $t=4$ and continued to $t=20$ with period 4. For the replay, we also used the checkpoint with the lowest logged training error.

\subsubsection{Time-varying SINDy (TVSINDy)}

The TVSINDy baseline~\cite{li2019discovering} fits time-varying coefficients to a library consisting of a constant and all state monomials of total degree at most three. In this formulation, the time dependence enters through the coefficients, and not through an explicit time variable in the library. This construction gives 10 terms for the two-dimensional systems and 20 terms for the Lorenz system.

We estimated the time derivatives from the sampled trajectories using centered finite differences at interior points and one-sided differences at the endpoints, and did so before selecting the fitting windows. For each forward window $[s,s+w]$, the observations and derivatives from all training trajectories were pooled, and the fitted coefficient matrix was assigned to the left endpoint $s$. We used a window width of $w=1$ and advanced successive windows by 0.1 time units. To support these windows, the data were generated up to one window width beyond the nominal fitting endpoint.

The coefficients were estimated by sequentially thresholded ridge regression, without library-column normalization. Starting from a ridge solution, the coefficients with absolute value below the threshold were set to zero, and the remaining coefficients were refitted separately for each state equation. This iteration was repeated until the zero pattern no longer changed or the maximum iteration count was reached. The fitting settings are given in Table~\ref{tab:TVSINDy-hyperparameters}.

\begin{table}[H]
  \centering
  \small
  \caption{\textbf{TVSINDy fitting settings for the numerical comparisons.} The fitting parameters were shared across the three numerical systems. Trajectory counts and time intervals were set separately for each experiment.}
  \label{tab:TVSINDy-hyperparameters}
  \begin{tabular}{ll}
    \toprule
    Setting & Value\\
    \midrule
    Polynomial degree & 3, including a constant\\
    Sine terms & Disabled\\
    Derivative estimator & Finite differences\\
    Forward-window width / advance & 1 / 0.1\\
    Absolute coefficient threshold & $5\times10^{-2}$\\
    Ridge penalty & $10^{-8}$\\
    Maximum threshold--refit iterations & 20\\
    Coefficient interpolation & Linear\\
    Reference and rollout integration & RK4, step $10^{-4}$\\
    \bottomrule
  \end{tabular}
\end{table}

Between the fitted times, the coefficient matrices were linearly interpolated, and outside the fitted range, the endpoint values were used. During trajectory integration, we evaluated the coefficients at the periodic time coordinate $\tau(t)=s_0+((t-s_0)\bmod T_{\mathrm{rep}})$, where $s_0$ is the first fitted coefficient time and $T_{\mathrm{rep}}$ is a prescribed repetition interval. This mapping was applied throughout the rollout, including the nominal fitting interval, and the state was carried forward without resets at repetition boundaries.

In the runs with a sampling interval of $0.1$, the nominal fitting endpoints were 3, 8, and 5 for the illustrative, Duffing, and Lorenz systems, respectively. Because of the forward windows, the corresponding observed-data endpoints were 4, 9, and 6. The evaluation endpoints were 10, 20, and 5, and the repetition intervals were 3, 4, and 5. We computed the errors separately over the nominal fitting interval, the full evaluation interval, and the times strictly beyond the nominal fitting endpoint. For the additional trajectories, we computed the errors over the latter two intervals.

\subsubsection{Evaluation across initial conditions and seeds}\label{sec:comparison-evaluation}

We evaluated KIND, neural ODE~\cite{Chen2018NeuralODE}, and TVSINDy~\cite{li2019discovering} against dense reference trajectories. For an evaluation grid containing $N_{\mathrm{eval}}$ times, the component-averaged MSE for one trajectory is defined as
\begin{equation}\label{eq:evaluation-mse}
  \mathrm{MSE}
  =\frac{1}{nN_{\mathrm{eval}}}
  \sum_{k=1}^{N_{\mathrm{eval}}}
  \|\widehat{\mathbf x}(t_k)-\mathbf x(t_k)\|_2^2.
\end{equation}
The measurement-grid and dense-grid errors follow the same definition, each on its respective grid. In addition to the trajectory used for visualization, we evaluated each method on $q_{\mathrm{extra}}=\lceil0.2q\rceil$ additional initial conditions, which amounts to 8, 200, and 20 trajectories for the illustrative, Duffing, and Lorenz systems, respectively. To obtain them, we generated $q+q_{\mathrm{extra}}$ initial conditions from the seed of each run and retained the final $q_{\mathrm{extra}}$ samples. Consequently, for the same seed, ensemble size, and uniform-sampling domain, all methods were evaluated on the same additional initial conditions. The plotted distributions consist of the trajectory-level errors on these initial conditions.

For the Duffing oscillator, all methods were evaluated over $[0,4]$ in-distribution and $(4,20]$ out-of-distribution, where the dynamics over $[0,4]$ were repeated for extrapolation. Although the neural ODE and TVSINDy models for this system were trained on measurements through $t=8$, we used only their dynamics over $[0,4]$ in this evaluation.

In the comparison, we used 36, 1,000, and 100 training trajectories for the illustrative, Duffing, and Lorenz systems, respectively, with a baseline sampling interval of $0.1$. We used four random seeds: 42, 84, 126, and 168. The baseline ensemble sizes and Hankel parameters are listed in Table~\ref{tab:hankel-settings}.

To obtain the error distributions, we pooled, for each method and plotted condition, the trajectory-level errors across the runs. Among these, we retained the finite, nonnegative values and removed the errors below $Q_1-3\,\mathrm{IQR}$ or above $Q_3+3\,\mathrm{IQR}$, where $\mathrm{IQR}=Q_3-Q_1$ is the interquartile range and $Q_1$ and $Q_3$ are the first and third quartiles. When the IQR was zero, no additional values were removed. For the sampling-interval plots, we applied this procedure separately at each sampling interval and summarized the retained values by their median and interquartile range.

As described in Materials and Methods in the main text, we measured the wall-clock time for the full analysis workflow, which includes data generation, model training or fitting, trajectory evaluation, plotting, and metric calculation. All timing comparisons were performed in the computational environment described there. Each run used eight CPU cores. In addition, KIND and neural ODE used the NVIDIA RTX PRO 6000 Blackwell GPU, whereas TVSINDy ran entirely on the CPUs.

\subsection{EEG feature construction and model analysis}\label{sec:eeg-implementation}

In the EEG analysis, we compared three types of 16-s segments, all of which begin in non-rapid eye movement (NREM) sleep. The segments centered on a transition contained 8 s of data on either side of the onset of wakefulness (NR:W) or rapid eye movement sleep (NR:R). For sustained NREM sleep (NR:NR), we selected the centers within uninterrupted NREM bouts, giving priority to the times with the longest uninterrupted NREM duration on both sides. 

For each segment, we constructed Hankel matrices with 30 columns, where each column stacks 40 consecutive feature vectors and adjacent columns are shifted by one sample. In TVERA, we retained two singular directions, which yields a pair of Koopman eigenvalues at each time step. At the rank-two cutoff, however, the modes that are retained can change over time, which can make the individual eigenvalues difficult to track. We therefore used a heuristic continuity criterion for autoencoder training: at every pair of adjacent time points, the two eigenvalues had to admit a one-to-one matching in which both distances in the complex plane were at most 0.3.

\subsubsection{EEG feature extraction}\label{sec:eeg-features}

The full feature list is given in Supplementary Table~1 in Li et al.~\cite{li2025falling}. We advanced a 1,500-sample window by 10 samples at a time and assigned each feature vector to the window center. Each vector therefore incorporated 3~s of EEG on either side of its timestamp, including at sleep-state transitions and segment boundaries. We standardized each feature using its mean and standard deviation over the recording.

We computed the differences between consecutive EEG samples and applied a zero-phase, second-order Butterworth bandpass filter (0.1--32~Hz) to the resulting signal. We used the processed signal for band powers and their ratios, peak frequencies, temporal coherence, phase--amplitude coupling, and \emph{catch22} descriptors~\cite{lubba2019catch22}. We estimated power spectra using seven tapers with a time--bandwidth product of 4. For temporal coherence, we divided each window into six 1-s subsegments and estimated magnitude-squared coherence for all 15 pairs using 55-sample Hamming windows with 50\% overlap. We averaged the spectra across pairs, interpolated the result onto a 0.5-Hz grid from 0 to 30~Hz, and averaged the bins within each band. For phase--amplitude coupling, we paired the phase of each lower-frequency band with the amplitude of each higher-frequency band.

We used the raw EEG for normalized Lempel--Ziv complexity and spectral slope. For complexity, we binarized each window at its mean and normalized the LZ76 parsing count $C$ as $C\log_2(N)/N$, with $N=1{,}500$~\cite{lempel1976complexity}. For spectral slope, we fitted a straight line to $\log_{10}$ power against $\log_{10}$ frequency over 0.1--32~Hz and used the negative of the fitted slope.

\subsubsection{Koopman and latent spectral summaries}

We fitted a separate Koopman-matrix autoencoder to each retained segment. As preprocessing, we matched the eigenvalues at successive times by minimum total distance, imposed a lower bound of 0.1 on their moduli, subtracted each mode's temporal mean, and divided by a common scale of 0.0093. The encoder and the decoder each had three hidden layers of width 256 with SiLU activations, and the latent space comprised 30 complex components. The model was trained on all overlapping windows of 20 consecutive spectra, with a batch size of 128. We used AdamW with initial learning rates of $10^{-3}$ for the networks and $10^{-2}$ for $M$, weight decay of $10^{-4}$, and gradient norm clipping at 1, and halved the learning rates every 1,000 epochs. We trained each model for 10,000 epochs. For the latent summaries, we used the checkpoint with the lowest total training loss.

For each retained segment, we calculated the Koopman eigenvalue variability $S_\Lambda$ and the normalized Frobenius distance $\lVert M-I\rVert_{F,\mathrm{effect}}$ as defined in Materials and Methods of the main text.
For segments with no effective components, this distance was undefined. For each animal and group (NR:NR, NR:W, and NR:R), we took the median of each measure across the retained segments with finite values, requiring at least five such segments. The three pairs of groups were then compared using two-sided Wilcoxon signed-rank tests on the animal medians, paired within animal, where each comparison required at least five animals with values in both groups.

\subsubsection{Frequency-dependent weighting}
In practice, a strict latent consistency constraint can cause the model to neglect the high-frequency components of $\lambda(t)$, driving the latent matrix $M$ toward the identity. Since these high-frequency components also play an important role in sleep-stage transitions, we relaxed the latent consistency constraint on them by using frequency-dependent weights. Specifically, the coefficient for component $j$ was
\begin{equation}\label{eq:eeg-frequency-weight}
  \omega'_{j,\mathrm{lin}}
  =\frac{\omega_{\mathrm{lin}}}{1+(f_j/f_s)^2},
  \qquad
  f_j=\frac{|\arg(m_j)|}{2\pi\Delta t},
\end{equation}
where the sampling interval was $\Delta t=0.04\,\mathrm{s}$, the reference frequency was $f_s=2\,\mathrm{Hz}$, and the latent consistency coefficient was $\omega_{\mathrm{lin}}=10$. The weights were computed from the current latent multipliers, without propagating gradients through them. Finally, we divided the weighted consistency error by the weighted mean squared deviation of the encoded targets about the per-coordinate mean across the batch and time steps, adding $10^{-12}$ to the denominator.

\section{Supplementary Figures}

Here, we provide seven supplementary figures. They illustrate the persistence of spatial patterns in the learned Koopman coordinates and the extrapolation of Koopman eigenvalues through latent evolution. They also show how estimation accuracy and computational cost vary with the number of training trajectories and how the sampling interval affects estimation accuracy.


\begin{figure}[tbp]
  \centering
  \includegraphics[width=0.95\columnwidth, height=0.62\textheight, keepaspectratio, page=1]{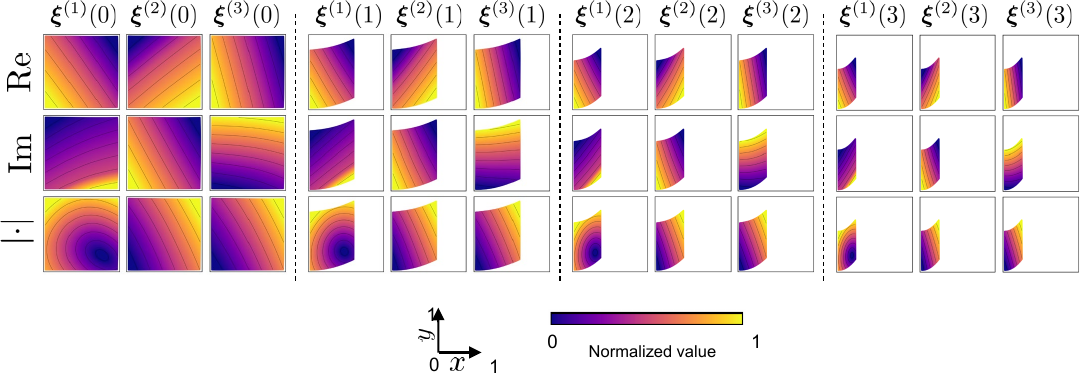}
  \caption{\textbf{Persistence of spatial patterns in the learned Koopman coordinates.}
    Heat maps show the real parts (top), imaginary parts (middle), and moduli (bottom) of the three Koopman coordinates in the illustrative example at $t=0,1,2,$ and $3$. The displayed heat maps contract toward the origin since the dynamics of the illustrative example converge to zero, but the characteristic spatial patterns of each coordinate persist across the four times.
    }
  \label{fig:Koopman-encoder-map}
\end{figure}

\begin{figure}[tbp]
  \centering
  \includegraphics[width=0.95\columnwidth, height=0.62\textheight, keepaspectratio, page=8]{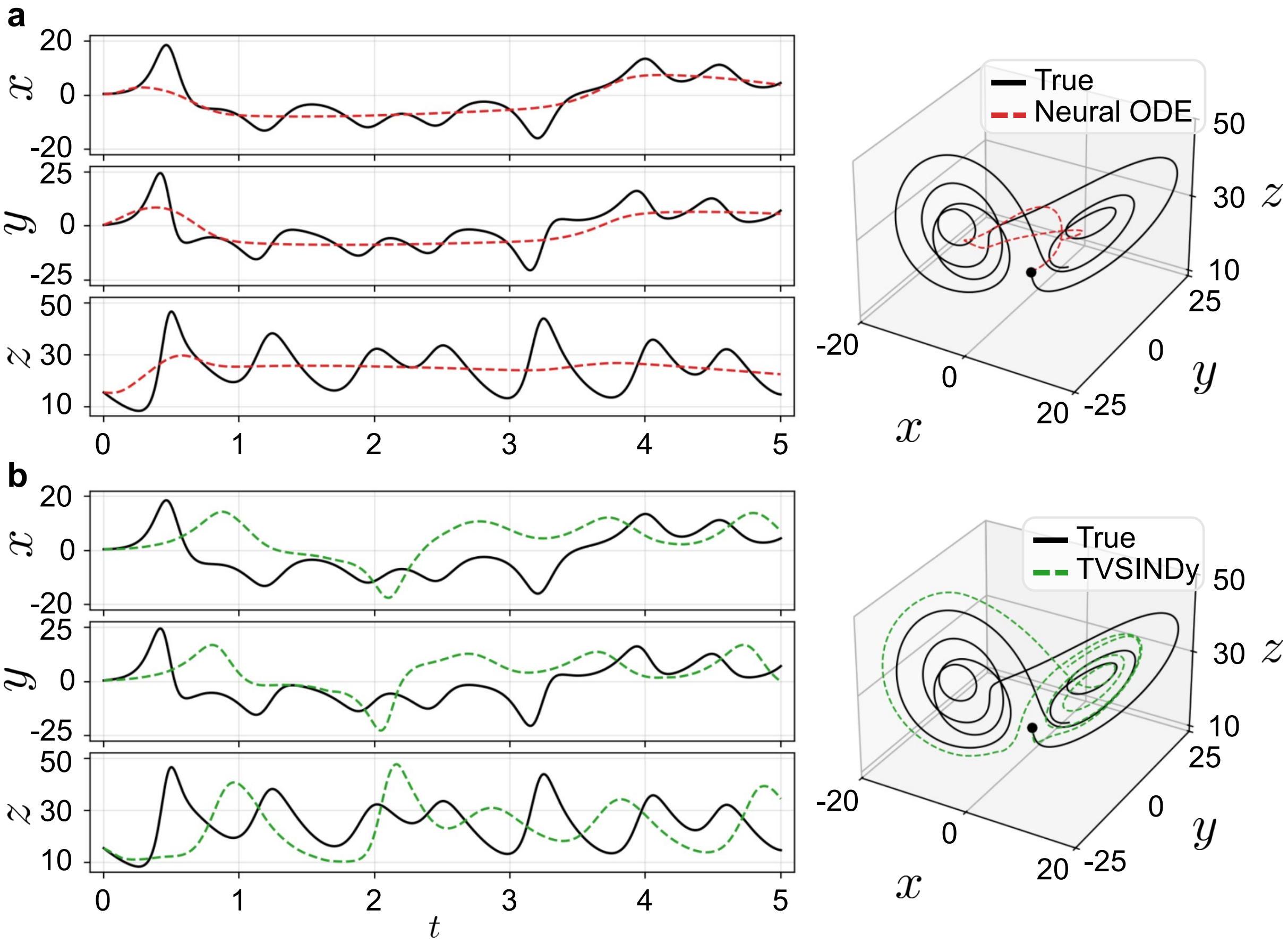}
  \caption{\textbf{Baseline trajectory estimates for the non-autonomous Lorenz system.}
  True and estimated trajectories from baseline methods, neural ODE \textbf{(a)} and TVSINDy \textbf{(b)}. Neural ODE follows the broad trajectory trend but smooths out rapid oscillations, whereas TVSINDy deviates in both the timing and amplitude of the oscillations.}
  \label{fig:NODE-TVSINDy-Lorenz}
\end{figure}

\begin{figure}[tbp]
  \centering
  \includegraphics[width=0.95\columnwidth, height=0.62\textheight, keepaspectratio, page=4]{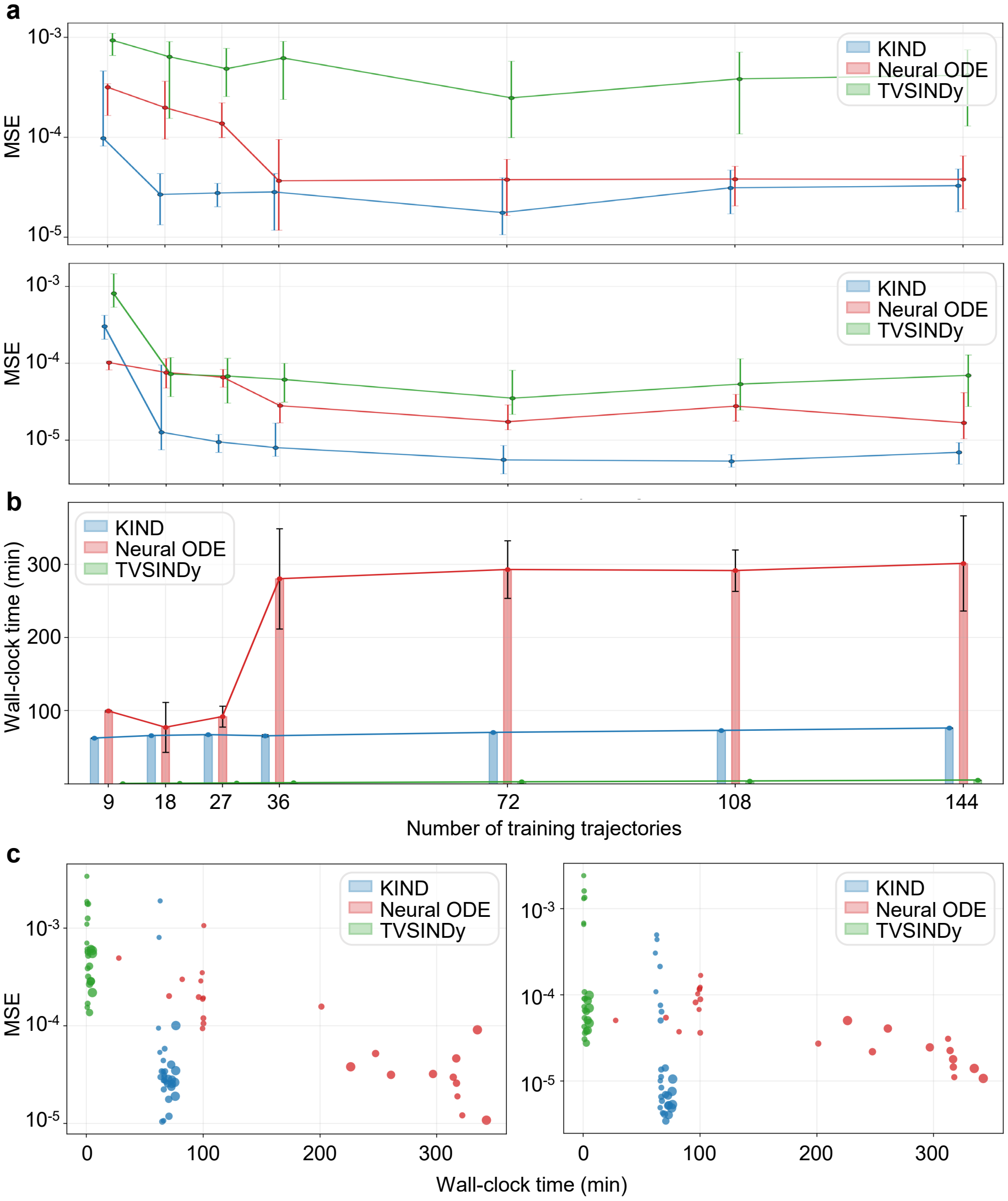}
  \caption{\textbf{Dependence on training trajectory count for the illustrative example.}
    Training ensembles contain 9, 18, 27, 36, 72, 108, or 144 trajectories. Blue, red, and green denote KIND, neural ODE, and TVSINDy, respectively. All results were evaluated on 20\% additional trajectories. To prevent outliers from distorting the figure, a 3-IQR filter was applied once when computing the error bars in \textbf{(a)} and \textbf{(b)}.
    \textbf{(a)} Median MSE with interquartile ranges for the in-distribution (top) and out-of-distribution (bottom) comparisons.
    \textbf{(b)} Mean wall-clock time, with error bars showing one sample standard deviation.
    \textbf{(c)} Wall-clock time versus median MSE for individual runs in the in-distribution (left) and out-of-distribution (right) comparisons. Larger circles indicate more training trajectories.
    The seeds, evaluation intervals, and filtering are described in Section~\ref{sec:comparison-evaluation}.
    For KIND, increasing the training ensemble from 9 to 18 trajectories sharply reduced the median MSE in both evaluation intervals. Further increases yielded smaller improvements, while the wall-clock time changed relatively little across the tested ensemble sizes. These results indicate that KIND can learn the illustrative dynamics from a relatively small training ensemble.}
  \label{fig:illustrative-training-trajectories}
\end{figure}

\begin{figure}[tbp]
  \centering
  \includegraphics[width=0.95\columnwidth, height=0.62\textheight, keepaspectratio, page=5]{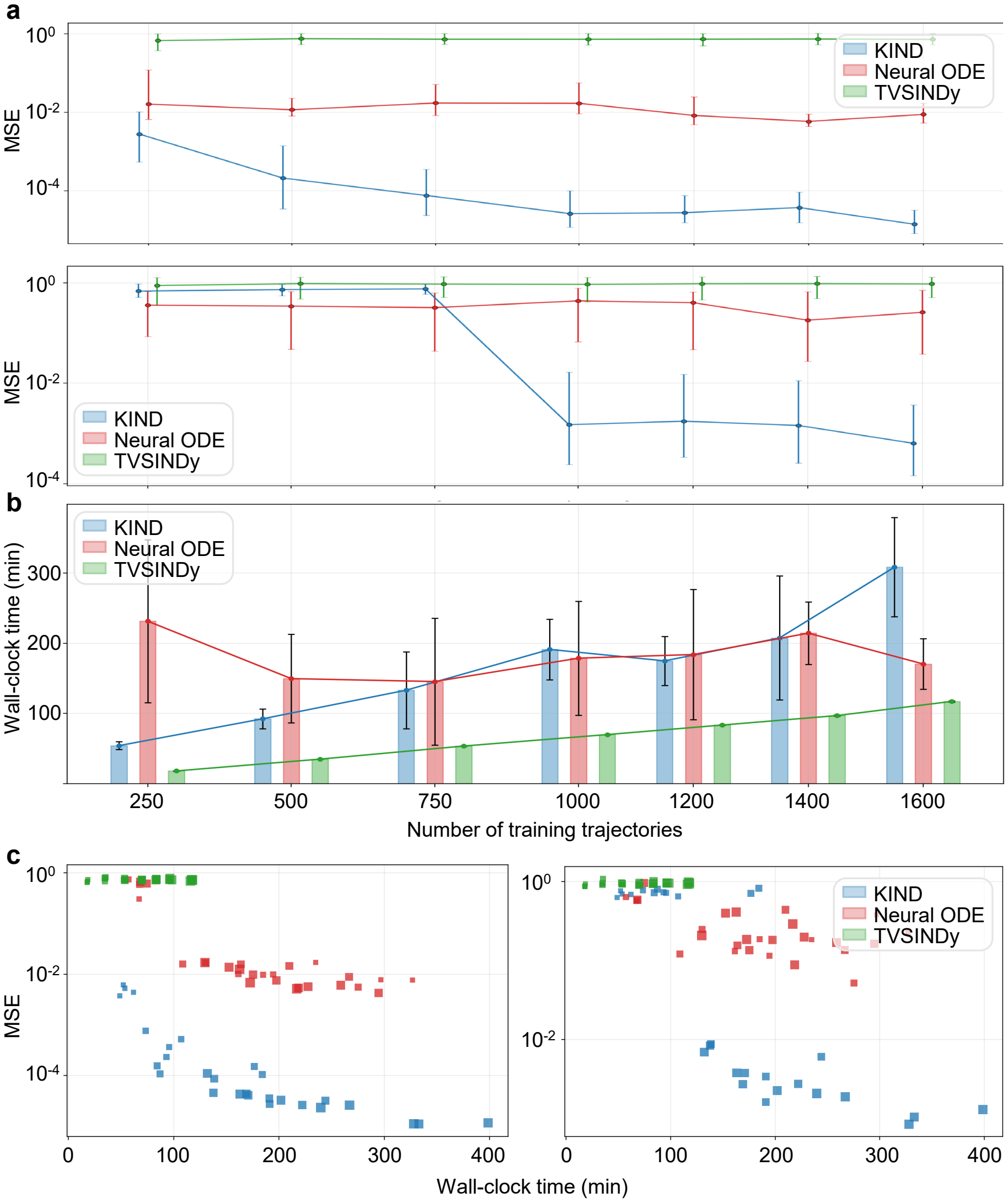}
  \caption{\textbf{Dependence on training trajectory count for the Duffing oscillator.}
    Training ensembles contain 250, 500, 750, 1,000, 1,200, 1,400, or 1,600 trajectories. Blue, red, and green denote KIND, neural ODE, and TVSINDy, respectively. To prevent outliers from distorting the figure, a 3-IQR filter was applied once when computing the error bars in \textbf{(a)} and \textbf{(b)}.
    \textbf{(a)} Median MSE across additional initial conditions, with interquartile ranges, for the in-distribution (top) and out-of-distribution (bottom) comparisons.
    \textbf{(b)} Mean wall-clock time, with error bars showing one sample standard deviation.
    \textbf{(c)} Wall-clock time versus median MSE for individual runs in the in-distribution (left) and out-of-distribution (right) comparisons. Larger squares indicate more training trajectories.
    The seeds and evaluation intervals are described in Section~\ref{sec:comparison-evaluation}.
    For KIND, the in-distribution error decreased as the training ensemble grew, whereas the out-of-distribution error remained high for 250--750 trajectories and dropped sharply at 1,000 trajectories. Further increases yielded comparatively modest error reductions while generally increasing the wall-clock time. Thus, in these experiments, accurate extrapolation of the Duffing dynamics requires a larger training ensemble than reconstruction within the training interval.}
  \label{fig:duffing-training-trajectories}
\end{figure}

\begin{figure}[tbp]
  \centering
  \includegraphics[width=0.95\columnwidth, height=0.62\textheight, keepaspectratio, page=6]{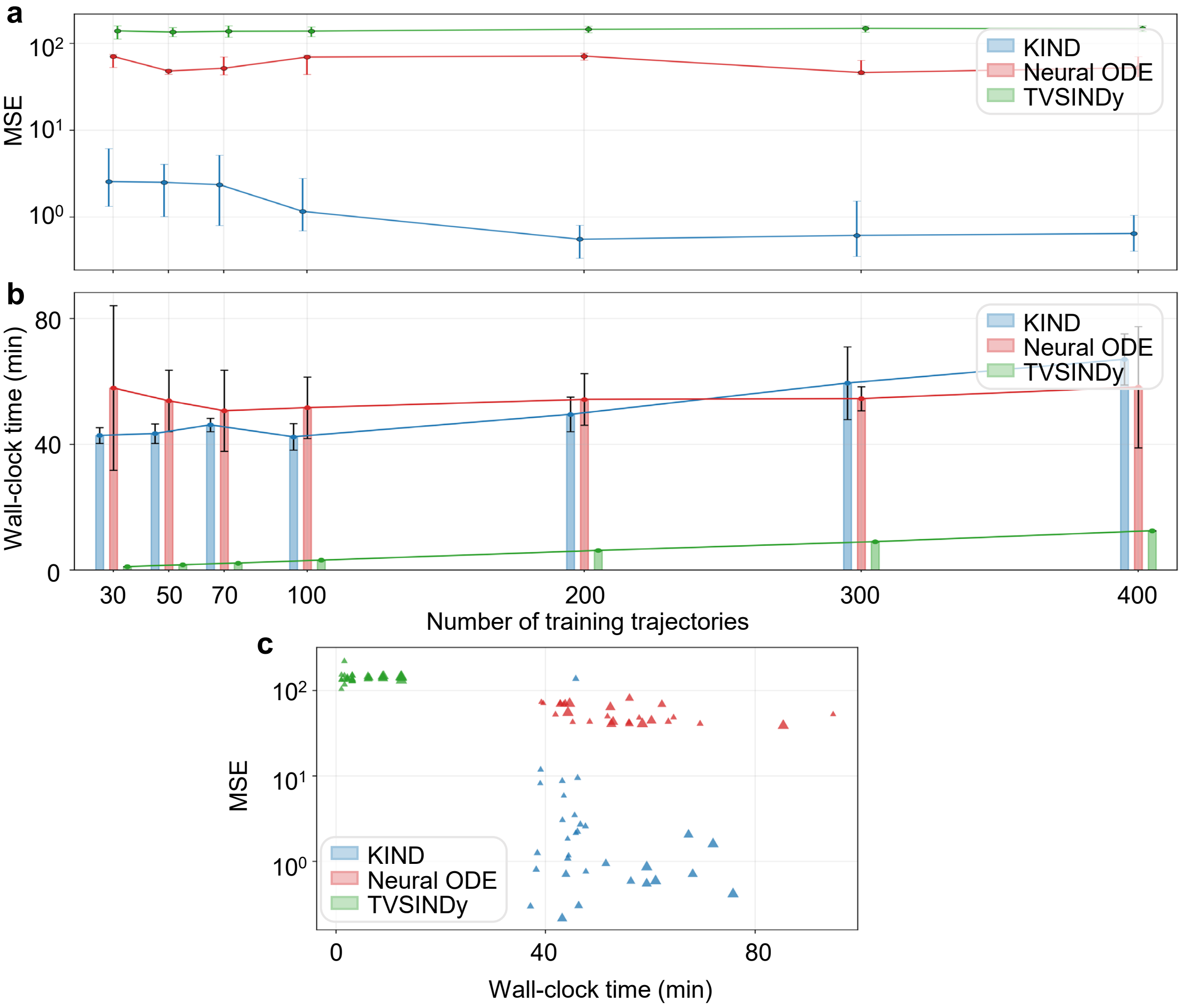}
  \caption{\textbf{Dependence on training trajectory count for the non-autonomous Lorenz system.}
    Training ensembles contain 30, 50, 70, 100, 200, 300, or 400 trajectories. Blue, red, and green denote KIND, neural ODE, and TVSINDy, respectively. To prevent outliers from distorting the figure, a 3-IQR filter was applied once when computing the error bars in \textbf{(a)} and \textbf{(b)}.
    \textbf{(a)} Median MSE across additional initial conditions, with interquartile ranges.
    \textbf{(b)} Mean wall-clock time, with error bars showing one sample standard deviation.
    \textbf{(c)} Wall-clock time versus median MSE for individual runs. Larger triangles indicate more training trajectories.
    The seeds and evaluation intervals are described in Section~\ref{sec:comparison-evaluation}.
    For KIND, the median MSE decreased as the training ensemble grew to 200 trajectories, with little further reduction at 300 or 400 trajectories despite the additional computation time. In contrast, the median errors of neural ODE and TVSINDy changed comparatively little over the tested range. These results show diminishing gains from increasing the training ensemble under the model and training settings used here.}
  \label{fig:lorenz-training-trajectories}
\end{figure}

\begin{figure}[tbp]
  \centering
  \includegraphics[width=0.95\columnwidth, height=0.62\textheight, keepaspectratio, page=7]{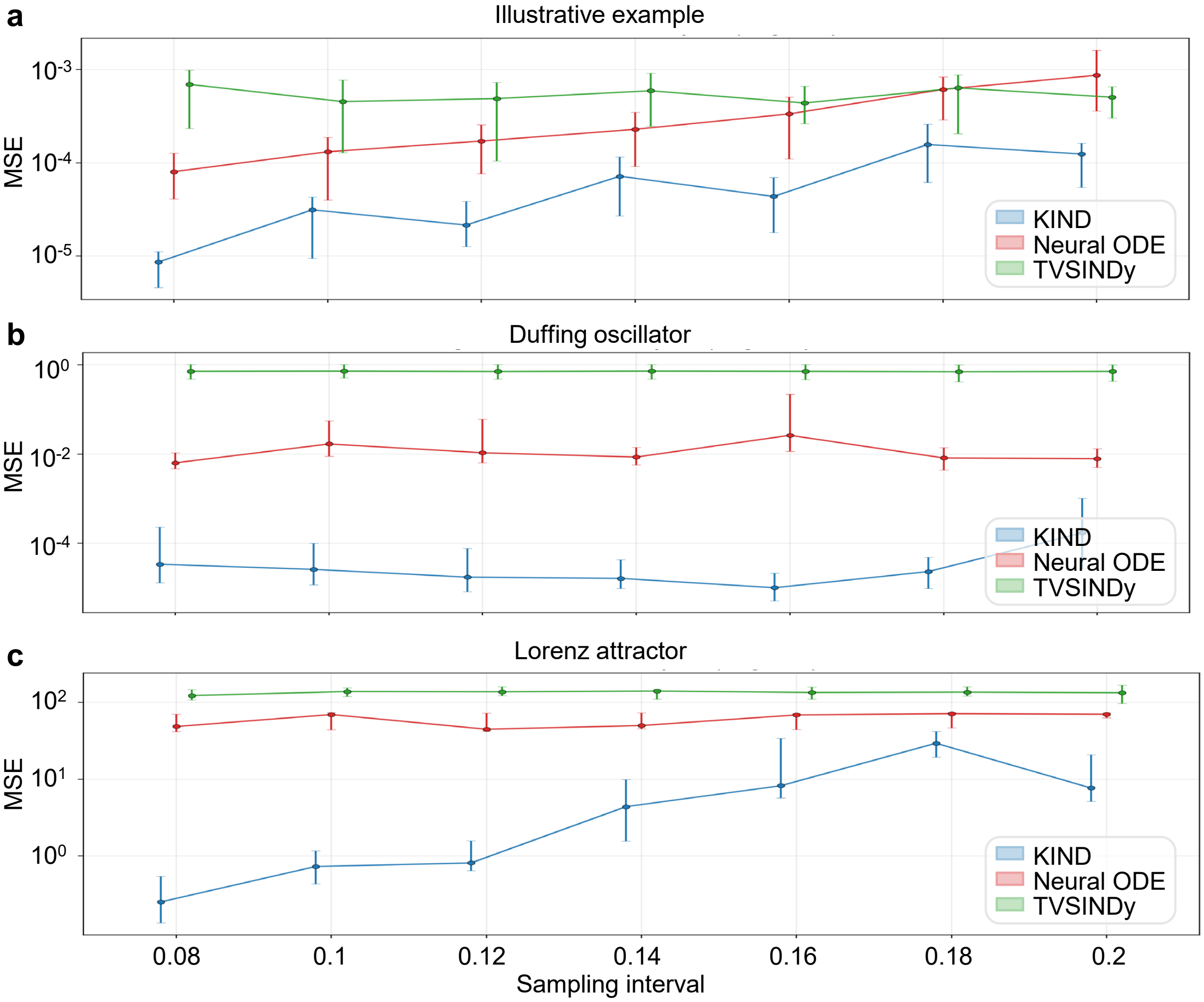}
  \caption{\textbf{Estimation error across sampling intervals.}
  Panels \textbf{(a--c)} show the illustrative example, Duffing oscillator, and non-autonomous Lorenz system, using 36, 1,000, and 100 training trajectories, respectively. The sampling interval ranges from 0.08 to 0.20 in increments of 0.02. Blue, red, and green denote KIND, neural ODE, and TVSINDy, respectively. At each interval, points show the median MSE across additional initial conditions pooled over the runs, and error bars span the first and third quartiles. Finite, nonnegative errors were retained, and the 3-IQR rule was applied before summarization, as defined in Section~\ref{sec:comparison-evaluation}. The errors were computed over the evaluation intervals described in that section.
  For KIND, the median MSE generally decreased as the sampling interval became smaller in the illustrative example and the non-autonomous Lorenz system, indicating that the reconstruction becomes more accurate as the measurements become more densely spaced. This decrease was particularly pronounced for the Lorenz system. In contrast, the Duffing error decreased when the sampling interval was reduced from its largest value, and remained relatively stable over the rest of the tested range. These results show that the sensitivity to temporal sampling depends on the system being reconstructed.}
  \label{fig:MSE-sampling-interval}
\end{figure}

\begin{figure}[tbp]
  \centering
  \includegraphics[width=0.95\columnwidth, height=0.62\textheight, keepaspectratio, page=3]{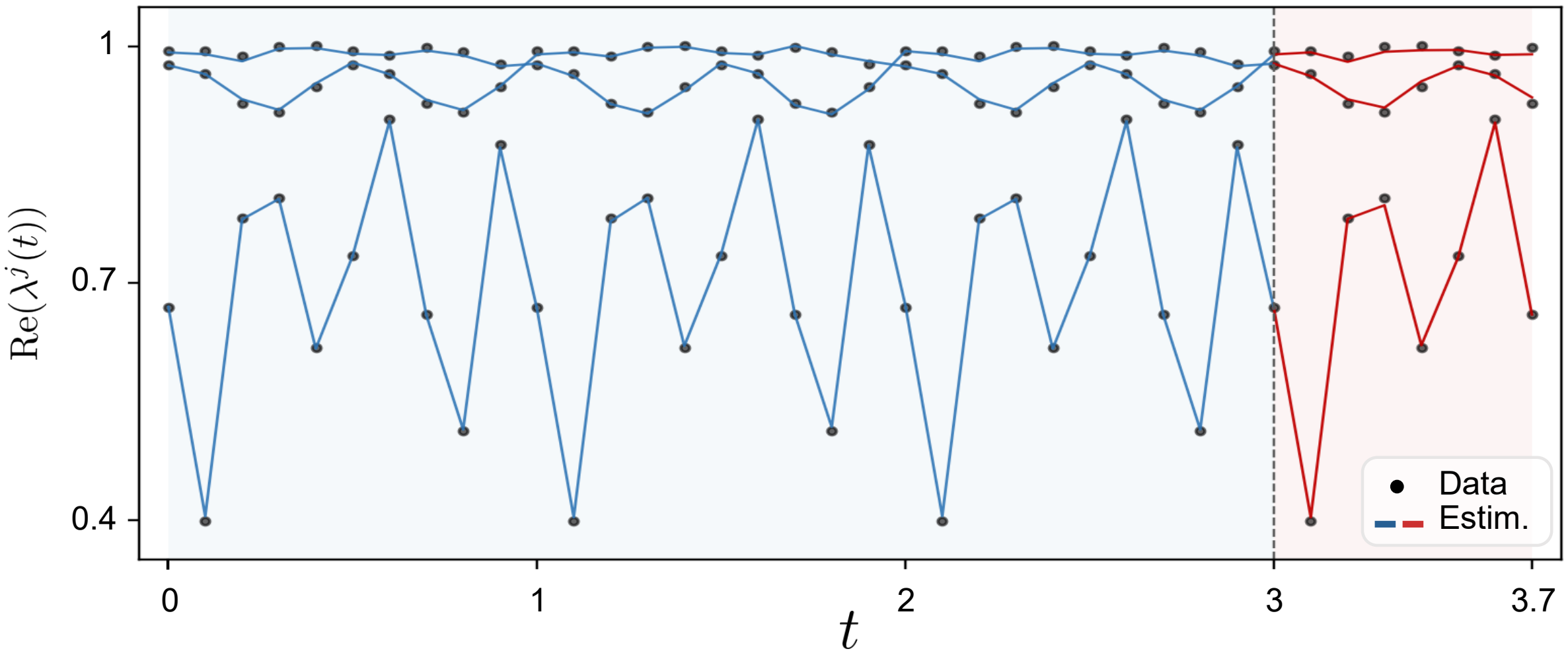}
  \caption{\textbf{Extrapolation of Koopman eigenvalues through latent evolution.}
    The real parts of three Koopman eigenvalue components are shown for the illustrative example. Black points show sampled eigenvalues, and blue and red curves show estimates within and beyond the training interval, respectively. The Koopman-matrix autoencoder was trained using eigenvalues up to $t=3$. Beyond this time, predictions were obtained as $v(M^{(t-3)/\Delta t}u(\Lambda_*))$, where $\Lambda_*$ is the final training matrix at $t=3$ and $\Delta t$ is the sampling interval. The predictions followed the eigenvalue trajectories through $t=3.7$, showing that latent evolution can extend the Koopman-matrix sequence without periodically replaying it. This continuation can help recover the estimation interval that is lost near the end of the observations because of the measurements required for Hankel construction.}
  \label{fig:eigenvalue-extrapolation}
\end{figure}

\FloatBarrier

\end{document}